\documentclass[11pt]{article}
\usepackage[T1]{fontenc}
\usepackage{lmodern}
\usepackage[letterpaper,hmargin=1.05in,vmargin=1.03in]{geometry}
\usepackage{microtype,booktabs,amsmath,amssymb,amsthm}
\usepackage[unicode,colorlinks=true,allcolors=black,pdfborder={0 0 0}]{hyperref}
\newcommand{\F}{\mathbb F}\newcommand{\A}{\mathbb A}\newcommand{\C}{\mathbb C}
\newcommand{\Z}{\mathbb Z}\newcommand{\Q}{\mathbb Q}
\newcommand{\OO}{\mathcal O}\newcommand{\PP}{\mathfrak P}\newcommand{\TT}{\mathcal T}
\newcommand{\KK}{\widetilde K}\newcommand{\ff}{\widetilde f}\newcommand{\VV}{\widetilde V}
\newcommand{\RR}{\widetilde R}\newcommand{\one}{\mathbf 1}
\newcommand{\GL}{\mathrm{GL}}\newcommand{\SL}{\mathrm{SL}}\newcommand{\SU}{\mathrm{SU}}
\newcommand{\U}{\mathrm U}\newcommand{\Gal}{\operatorname{Gal}}\newcommand{\Fr}{\operatorname{Fr}}
\newcommand{\Nrd}{\operatorname{Nrd}}\newcommand{\Nm}{\operatorname{N}}\newcommand{\tr}{\operatorname{tr}}
\newcommand{\End}{\operatorname{End}}\newcommand{\St}{\mathrm{St}}\newcommand{\diag}{\operatorname{diag}}
\newcommand{\vol}{\operatorname{vol}}
\newcommand{\Int}{\operatorname{Int}}
\newcommand{\ma}{\mathfrak a}
\newcommand{\mb}{\mathfrak b}
\newcommand{\ggE}{\mathcal G_E}
\newcommand{\girth}{\operatorname{girth}}
\newcommand{\Res}{\operatorname{Res}}
\newcommand{\Tr}{\operatorname{Tr}}
\newcommand{\eps}{\varepsilon}
\newcommand{\jet}{K(N)}
\newcommand{\bbU}{\mathsf u}
\newtheorem{theorem}{Theorem}
\newtheorem{proposition}{Proposition}[section]
\newtheorem{lemma}[proposition]{Lemma}
\newtheorem{corollary}[proposition]{Corollary}
\numberwithin{equation}{section}

\hypersetup{pdftitle={Ramanujan graphs of degree q³ + 1 with girth constant 8/5},
 pdfauthor={Elias Badalov},pdfsubject={Frobenius traces at infinity and at a division place}}
\begin{document}
\begin{center}
{\LARGE Ramanujan graphs of degree \(q^3+1\)\\[3pt]
with girth constant \(8/5\)\par}
\vspace{12pt}
{\large Elias Badalov}\\[3pt]
Independent researcher\\
\href{mailto:ebadal.research@gmail.com}{ebadal.research@gmail.com}\\[3pt]
December 30, 2026
\end{center}

\begin{abstract}
For each prime power \(q\) we construct a tower of bipartite
Ramanujan graphs of degree \(q^3+1\) and girth
\(\frac85\log_{q^3}N+O_q(1)\) on \(N\) vertices.
Adapting Double Agent's unitary tree method, we fix two auxiliary
primes so that the girth at depth \(2r\) is \(8r\) for \(r\) in
explicit infinite arithmetic progressions. For \(q=2\) we bound
the number of shortest cycles from below along one progression.
For our unitary graphs over \(\F_q(T)\), the Ramanujan bound holds
for all admissible triples of marks with the specified local data and every
nonzero triple of nonnegative radical depths.
When all three depths are positive, a twist exchanges two spaces of
fixed vectors at infinity, cancelling each length-two contribution
to a signed trace comparison with \(\GL_4\). When a depth is zero,
a Frobenius test at that place excludes a length-two match.
\end{abstract}

\section{Introduction}\label{sec:intro}
A graph of large girth can retain eigenvalues strictly between
the tree spectrum and the valency. For the unitary tree considered
here there is a specific obstruction. A residual representation
on the linear group can reproduce the local trace data of
\(\pm q(q+1)\) at infinity. We rule out this contribution
without changing the component on which the eigenvalue was given.

Double Agent \cite[Theorems 1.1, 1.2 and 8.9, Corollary 8.10]{DA}
obtained the lower girth coefficient \(8/5\) over number fields for
every degree \(q^3+1\), with a matching upper bound for a family of
degree \(28\). Their unitary tree, determinant bound and quaternion
centralizer are the starting point for our construction over a rational
function field. We fix the two auxiliary primes before varying the
depth. The resulting tower has exact girth on explicit progressions and
keeps both auxiliary unit groups available for the spectral argument.

Under the endoscopic inputs of Dalal, M\'{i}nguez and Zou
\cite[\S1.2.3 and Theorem 3.3.1(2)]{DMZ}, their theorem gives the
Ramanujan bound for the Double Agent families of Theorems 1.1 and 1.2
in \cite{DA}. In these families the order has full units at a split
division place, where the valuation quotient is abelian. The reduced
norm on the corresponding unitary congruence lattice is a global
norm-one unit, and the congruence forces it to be one, so the adelic
component gives the same special unitary graph.
Over function fields, Lomel\'{i} \cite[Theorems 6.1 and 7.5]{LomeliU}
proves base change and temperedness for globally generic cuspidal
representations of quasi-split unitary groups. Here the spectral
argument treats the full adjacency spectrum of the quotients of the
unitary division-algebra group.

\paragraph{The graphs.}
Put \(q=p^\nu\), \(F=\F_q(T)\), \(E=\F_{q^2}(T)\), and let bar
conjugate the constants over \(F\). Write \(\beta=q^3\).
We mark three distinct places \(s,\ma,\mb\) of \(F\) of degrees \(2,6,6\),
identified with their monic irreducible polynomials.
Each splits into two places of \(E\), called mates.
Call the marks \emph{admissible} if a root \(t\) of each, in its
own residue field, satisfies the following two tests.
For odd \(q\), \(t\) and \(t^2+4\) must be nonsquares.
For even \(q\), \(c_1t\) and \(c_2/t\) must have absolute trace one
for the same \(c_1,c_2\in\F_q^\times\) at all three places. We construct a
division algebra of degree four \(D/E\) with unitary involution \(*\),
and write \(G=\U(D,*)\), \(H=\SU(D,*)\).
Let \(\Gamma_{ijk}\) be the subgroup of \(H(F)\) with the indicated
finite depths at the three marks (radical powers, with zero for full
units) and fixed full compact conditions
elsewhere, as specified in Section~\ref{sec:data}. For the tree
\(\TT\) at infinity we use
\[
 Z_{ijk}=\Gamma_{ijk}\backslash\TT,\qquad X_h=Z_{h00},\qquad
 Y_h=Z_{h11}.
\]
All depth indices are nonnegative integers and \(h\ge1\).
A positive depth at \(s\) makes both actions free. The two auxiliary
conditions give a regular covering \(Y_h\to X_h\).

Edges have length one. We count both shores in \(N_h=|V(X_h)|\).
Adjacency means \(Af(x)=\sum_{y\sim x}f(y)\) on all vertices
with counting measure. Write \(d=\beta+1\).

\begin{theorem}\label{th:main}
For every \(q=p^\nu\) and every
admissible \(s\) (with \(c_1,c_2\) fixed when \(p=2\)) one can
choose two distinct admissible sextics, one algebra with involution,
one system of orders and one embedded quaternion group so that the
following hold simultaneously.
\begin{enumerate}
\item For all \(h\ge1\), \(X_h,Y_h\) are finite connected simple
bipartite \(d\)-regular graphs. The map \(Y_h\to X_h\) is a regular
cover with \(c_6^2\) sheets, \(c_6=(q^{24}-1)/(q^6-1)\). We have
\begin{align*}
 N_h/N_1&=q^{8(h-1)-2\lfloor(h-1)/4\rfloor},\\
 4h&\le\girth(X_h)\le4h+32,\qquad
 4h+24\le\girth(Y_h)\le4h+54 .
\end{align*}
In particular \(\girth(X_h)=\frac85\log_{q^3}N_h+O_q(1)\).
\item Put
\[
 m_q=(q^{12}-1)/\gcd(2,q-1),\qquad
 r_0=\begin{cases}3&q=2,\\1&q>2.\end{cases}
\]
For every positive \(r\equiv p^j r_0\bmod m_q\) with \(j\ge0\),
\(\girth(X_{2r})=8r\). The witnesses have exact depths
\((2r,0,0)\). In fact any translation in \(\Gamma_{2r,0,0}\)
of length \(8r\) has these exact depths by the determinant bound.

\item For \((i,j,k)\ne(0,0,0)\) the graph \(Z_{ijk}\) is finite,
connected, simple, bipartite and \(d\)-regular. Its two valencies
are simple and
\begin{equation}\label{eq:closed}
 \operatorname{Spec}(Z_{ijk})\setminus\{-d,d\}
        \subseteq [-2q^{3/2},2q^{3/2}].
\end{equation}
This assertion holds for every admissible choice of the three marks
with the specified local data.
\item For \(q=2\), \(r=3+8190j\), \(j\in\Z_{\ge0}\), put \(N=N_{2r}\).
Then \(N=N_1\,2^{15r-7}\). The number of distinct shortest cycles
in \(X_{2r}\), without a base point or orientation, is at least
\[
       85\,\frac N{N_1}
       \max\left\{2,\frac{2^{2r}}{8r(2r+1)}\right\}.
\]
In particular it is \(\gg N^{17/15}/(\log N)^2\).
\end{enumerate}
\end{theorem}

\paragraph{How the spectral arguments fit together.}
Sections~\ref{sec:data}--\ref{sec:compatibility} construct the
graphs and prove the arithmetic estimates. The particular sextics
in part 2 ensure translations of the required length.
The eigenvalue argument uses only the local forms and levels.

On one shore the operator \(A^2-dI\) removes immediate returns.
We extend a solution by zero at its original adelic level before
pulling back the entire preimage. V.~Lafforgue's decomposition
\cite[Theorem 12.3]{VL} and Li-Huerta's comparison
\cite[Theorem A, \S6.16]{LH} then apply to a single embedded
summand that is nonzero over the original component.
At infinity the induction rule of Fargues and Scholze
\cite[Corollary IX.7.3]{FS} determines two coordinates.
Comparison on the constants determines the other two.

The signed trace in Section~\ref{sec:trace} compares joint systems
of spherical operators, with multiplicities on the entire adelic
space. Global Jacquet--Langlands \cite[Theorem 3.2]{BR} and the
discrete classification \cite{MW} leave repetition lengths one,
two and four. For length one we use the cuspidal correspondence,
including ramified local factors \cite[VI.9--10]{LL}.
The first infinity trace excludes lengths one and four in the open gap.
Section~\ref{sec:comparison} shows that the length-two contribution
vanishes for every strictly positive triple. Without using that
cancellation, Section~\ref{sec:aux} excludes a matching length-two
system whenever a mark retains its full unit group. For such a
system it uses the good-place shifts and a test at that mark.
Lemma~\ref{lem:end} gives the equality condition
at both ends of the closed interval. We do not determine whether
they occur. Appendix~\ref{app:cycles} proves the counting bound
more generally for all odd \(r\) passing the binary subgroup test.

\section{The algebra and the finite levels}\label{sec:data}

Write \(\A_F\) for the adèles and \(F_v\) for a completion, \(Q_v=q^{\deg v}\) for its residue
cardinality and \(\pi_v\) for a uniformizer. We normalize the
valuation by \(v(\pi_v)=1\). Degrees on any function field are taken
over its full constant field. We use \(|x|_v=Q_v^{-v(x)}\)
and the analogous normalization over an extension. Thus the two mates above \(s\) have
degree one over \(\F_{q^2}\), and the mates above \(\ma,\mb\)
have degree three.

\subsection{Two residue conditions at each mark}
First choose \(s\), fixing \(c_1,c_2\) when \(p=2\).
The following construction works for any two distinct admissible
sextics. Section~\ref{sec:sharp} supplies them with one extra
residue condition to attain equality. One residue condition gives the local degree in the cyclic quartic \(L_0/E\) below.
The other makes the same places inert in the quadratic field used
in Section~\ref{app:placement}.

\paragraph{Characteristic two.}
Choose \(\omega\in\F_{q^2}\setminus\F_q\) and take its prime as \(s\).
Both \(\omega\) and \(\omega^{-1}\) have nonzero trace to \(\F_q\).
The trace pairing gives \(c_1,c_2\in\F_q^\times\) such that
\(c_1\omega,c_2/\omega\) have absolute trace one. Use these same two constants at the sextics.

Over \(F\) use the equations
\[
      y^2+y=c_1T,\qquad z^2+z=y^3+y^2.
\]
The successive pole orders one and three give total ramification at
infinity, while finite places are unramified. The map
\(\sigma(y,z)=(y+1,z+y)\) has order four. Extend constants to \(E\)
to obtain \(L_0\), with bar fixing \(y,z\). Total ramification
preserves the degree under this extension. At each marked mate the
first trace test forces a generator of the cyclic group as Frobenius.

\paragraph{Odd characteristic.}
Require \(x\) and \(x^2+4\) to be nonsquares in the field of size
\(R=q^2\) or \(q^6\). Fix \(\iota\in\F_{q^2}\) of order four.
On removing \(0,\pm2\iota\), the quadratic character sums on \(x\)
and \(x^2+4\) have absolute value at most two and value \(-2\),
respectively. For the second, count the solutions to
\((y-x)(y+x)=4\) before removing zero. The sum on the product
has absolute value at most \(2\sqrt R\) by Hasse--Weil on the
smooth cubic \(y^2=x(x^2+4)\) \cite[Corollary 1.3]{Ko}. Expanding the indicators gives
at least \((R-3-2\sqrt R)/4\) choices. For \(R=q^2\) this suffices
from \(q=5\) on. At \(q=3\) a root of \(T^2+T+2\) works since both
norms to \(\F_3\) are \(2\). No element of \(\F_q\) works at degree two.

Take \(L_0=E(t)\), \(t^4=T\), with \(\sigma t=\iota t\) and bar
fixing \(t\). The residue fields at the marked mates contain
fourth roots of unity. A nonsquare has order four modulo fourth
powers there, giving unramified local degree four.

\subsection{The involution and its local forms}
Choose a first mate over each mark and let \(P_\star\) be the product
of their monic polynomials. Write
\[
 D=(L_0/E,\sigma,\alpha),\qquad
 \bbU^4=\alpha,\qquad \bbU x=\sigma(x)\bbU\quad(x\in L_0).
\]
Here \(D\) has \(L_0\)-basis \(1,\bbU,\bbU^2,\bbU^3\).
If bar commutes with \(\sigma\), put
\(\alpha=P_\star/\bar P_\star\) and \(\bbU^*=\bbU^{-1}\).
If \(q\equiv3\bmod4\), bar inverts \(\sigma\). In this case
take for \(\alpha\) the product of the three monic base primes,
of degree \(14\), and set \(\bbU^*=\bbU\).
Together with bar on \(L_0\), these prescriptions respect the
relations in reverse order and give an involution of the second kind.
At each marked mate the parameter has valuation \(1\) or \(-1\)
in an unramified quartic presentation. Thus the local algebra is
division, and so is \(D\). At every other unramified place the unit
parameter is a norm and the algebra splits.

At nonsplit places of \(E/F\) we realize \(\bbU=b_0\sigma\) on the
local algebra of \(L_0\), with \(\Nm_{L_0/E} b_0=\alpha\).
Use the hermitian form
\(\Tr_{L_0/E}(C x\bar y)\) with \(\bar C=C\).
Moving \(\sigma\) across the trace gives the adjoint condition
\begin{equation}\label{eq:adjoint}
 \frac{\sigma C}{C}=
 \begin{cases}
 b_0\bar b_0 & \text{if bar commutes with }\sigma,\\
 b_0/\sigma(\bar b_0) & \text{if bar inverts }\sigma .
 \end{cases}
\end{equation}
In a bar-fixed basis the determinant valuation modulo two is the
discriminant exponent plus \(v(\Nm_{L_0/E} C)\).
At an ordinary unramified finite place choose a unit \(b_0\).
In the commuting case the right side has norm one in the cyclic étale algebra
fixed by bar, so Hilbert 90 gives \(C\) there. In the inverting
case the right side has norm one and bar sends solutions to solutions.
Their ratio is scalar, so scalar Hilbert 90 makes \(C\) bar-fixed.
The component valuations are equal by \eqref{eq:adjoint} and
transitivity, and base scaling makes them zero. Thus the integral
étale trace lattice is self-dual. This includes zero in characteristic
two.

\paragraph{Tame zero.}
In odd characteristic let \(\xi\) generate \(\F_{q^2}^\times\).
Then \(\alpha(0)\) is \(\xi^{(1-q)r}\) in the commuting case and
\(\xi^{(1+q)r}\) in the inverting case, with \(r\) odd.
Indeed a nonsquare root of a selected prime has nonsquare norm to
the coefficient field of its factor. There are three such factors.
The signs are squares over the quadratic constants, and the base
primes have even degree. Divide the indicated exponent by four to
obtain the exponent of the constant part of \(b_0\), and multiply
this fourth root by the principal fourth root of
\(\alpha/\alpha(0)\). The right side of \eqref{eq:adjoint} is then
\(\xi^{(1-q^2)r/4}\) in both cases. This is a primitive fourth root,
so take \(C=t^{\ell_0}\) with \(\ell_0=1\) or \(3\) as required.
The different is \((t^3)\). Hence
\[
  (t^n\OO_{L_0})^\vee=t^{-3-\ell_0-n}\OO_{L_0},\qquad
  \Lambda_0=t^{-(3+\ell_0)/2}\OO_{L_0}
\]
in the completion at zero. We use the \emph{full} stabilizer of
\(\Lambda_0\). Requiring preservation of the entire flag of powers
of \(t\) would impose an extra condition.

\paragraph{Infinity.}
In odd characteristic take the principal fourth root \(b_0\)
of \(\alpha\) and \(C=1\) in the commuting case. Otherwise put
\(b_0=t^{14}(\alpha/T^{14})^{1/4}\), using the principal root,
and \(C=t^{-14}\). Since \(\Nm t=-T\), these choices satisfy the
norm and adjoint conditions. The tame discriminant exponent is three
and the multiplier changes its parity by zero.

In characteristic two, use local and global Artin reciprocity
\cite[Theorem 27.2]{LCF}, \cite[Proposition 28.3 and Theorems 28.4, 28.8]{GCF}.
The image of \(P_\star\) at infinity in the quartic group is odd,
by its three finite prime zeros with odd Frobenius. Bar centralizes
this group, so \(\alpha\) is a norm. Choose \(b_0\) and solve the
commuting equation as before. The quartic at infinity is obtained by extension of constants
from the totally ramified cyclic quartic over \(F_\infty\)
defined by the same equations. The image of \(F_\infty^\times\) is
even by norm functoriality down the constant quadratic extension.
Indeed restriction on the quartic groups is an isomorphism by total
ramification, and the norm of a base scalar is its square.
If \(v_{L_0}(C)\) were even we could write \(C=z\bar z\) by
unramified quadratic norms. Then \(b_0z/\sigma(z)=y/\bar y\)
by Hilbert 90. Taking quartic norms puts \(P_\star\) in the product
of the quartic norm group and \(F_\infty^\times\), a contradiction.
The discriminant exponent is even, since in characteristic two the
determinant of the matrix of embeddings is Galois fixed and its
square is the discriminant. Total ramification gives
\(v(\Nm C)=v_{L_0}(C)\), which is odd.

This finishes the splitting checks and gives odd determinant parity
at infinity. Over an unramified quadratic extension a nondegenerate
hermitian form diagonalizes, also in characteristic two by the
nondegenerate trace pairing. Units are norms and rescaling changes
valuations by even integers. Two entries of equal parity give a
hyperbolic plane. Thus every finite nonsplit form is hyperbolic,
and at infinity the space is a hyperbolic plane plus
\(\langle1,\pi\rangle\), where \(\pi=T^{-1}\).

\subsection{One system of orders}\label{sec:orders}
For a place \(v\) let \(\OO_v\) denote the ring of integers of \(F_v\).
The group \(G\) is defined by \(gg^*=1\).
The reduced norm on \(G\) takes values in the norm-one torus of
\(E/F\), with kernel \(H\). At each unmarked split pair fix a first mate
as in Lemma~\ref{lem:density}. At a split place project to the first
mate \(w\), using inverse adjoint to determine the other component.
At the marks put \(v_D=v_w\circ\Nrd\), with value four on a central
uniformizer. For the maximal order and its radical set
\[
 U_0(v)=\OO_{D_w}^{\times},\qquad
 U_i(v)=1+\PP_w^i\quad(i>0),\qquad
 J_i(v)=U_i(v)\cap\ker\Nrd .
\]
Here \(\Nrd\) denotes the reduced norm of the indicated algebra.
Let \(K_f(i,j,k)\subset G(\A_{F,f})\) use the \(U\)-groups in the
order \(s,\ma,\mb\). At every other finite split pair use full
matrix lattice units on one mate and the adjoint order on the other.
At nonsplit finite places use the full self-dual lattice stabilizers
just constructed. Choose the lattices coherently, agreeing with the
integral crossed order almost everywhere. The graph groups are
\begin{equation}\label{eq:Gamma}
 \Gamma_{ijk}=\{\gamma\in H(F)\mid \gamma_f\in K_f(i,j,k)\}.
\end{equation}
Here \(\A_{F,f}\) is the ring of adèles away from infinity.
The ambient arithmetic lattice is \(\Gamma_{000}\).
In both graphs the moving subgroup is \(J_h(s)\).

\section{The tree and the determinant bound}\label{sec:tree}

Put \(k=F_\infty\), \(k'=E_\infty\), and \(\OO=\OO_{k'}\).
For the hermitian dual \(\Lambda^\vee\), take as vertices the
\(\OO\)-lattices satisfying
\[
       \pi\Lambda^\vee\subseteq\Lambda\subseteq\Lambda^\vee .
\]
Join distinct comparable lattices by one edge. Their types
\(t(\Lambda)=\operatorname{length}_{\OO}(\Lambda^\vee/\Lambda)\)
are one and three by parity. An inclusion changes type by twice the
colength, so neighbors differ by colength one.

\begin{lemma}\label{lem:tree}
The resulting graph \(\TT\) is a tree of degree \(q^3+1\).
Both \(G(k)\) and \(H(k)\) are transitive on each type and on edges.
The full \(G(k)\)-fixer \(P\) of a type-one vertex \(o\) is transitive
on every even sphere about \(o\).
\end{lemma}
\begin{proof}
At type one the subneighbors are inverse images of perpendiculars to
isotropic lines in \(\Lambda/\pi\Lambda^\vee\). At type three the
superneighbors correspond to isotropic lines in
\(\Lambda^\vee/\Lambda\) with the form multiplied by \(\pi\).
Both descriptions follow by dualizing the one-step inclusion. The two
residual spaces in question are nondegenerate hermitian ternaries.
A hyperbolic chart has \(q^2\) choices of one coordinate and \(q\)
solutions of a trace equation for the other. There is one further
line, giving the stated degree.

Fix an isotropic vector \(e\ne0\). Put
\(n=\min\{i\mid\pi^ie\in\Lambda\}\).
The height \(2n+\one_{t(\Lambda)=1}\) decreases by one at exactly
one neighbor and increases by one at the rest. At type one the
primitive vector has nonzero image in the ternary, since otherwise
division by \(\pi\) would give an isotropic line in the complementary
residual one-space. Only the perpendicular to its own line contains
that image, by Witt index one in the ternary. At type three the
primitive vector belongs to \(\pi\Lambda^\vee\) by anisotropy of
the residual one-space, and exactly one enlargement permits division
by \(\pi\). A highest vertex of a cycle would have two descending
neighbors.

At type one, \(e_0=\pi^ne\) has an integral dual vector \(f_0\)
which we make isotropic by a trace correction. The orthogonal
complement lattice \(C'\) projects to the unique maximal integral
lattice of \(e^\perp/k'e\). Indeed in \(\langle1,\pi\rangle\)
integral-norm vectors form exactly the coordinate lattice by parity,
and \(C'\) already has determinant valuation one.
Successive type-one vertices on the descending ray are
\begin{equation}\label{eq:axis}
  \OO\pi^{-i}e_0+\OO\pi^if_0+C',\qquad i\ge0,
\end{equation}
with consecutive intersections between them. For two such rays
align the powers of \(e\). Lifts of a common basis of the plane
differ by fixed multiples of \(e\), eventually absorbed by the
expanding line. Vectors dual to the same \(e\) differ in \(e^\perp\),
and their difference is absorbed after multiplication by the opposite
power. Thus the rays coalesce, proving connectivity. Allowing every
\(i\in\Z\) in \eqref{eq:axis} gives a geodesic with two edges per step.

Adapted Witt bases give transitivity on pairs of a type-one vertex
and an isotropic line. Every segment starting at \(o\) and ending at
type one extends along such a line. At the last vertex choose one of
two opposite Witt directions avoiding the incoming edge. Coalescence
and uniqueness of paths identify the extension with the ray from \(o\)
in that direction. This proves the sphere assertion. Extend any incident
edge by one step. Transitivity on the resulting distance-two sphere
and uniqueness of paths give transitivity on incident edges. A norm-one scalar on an anisotropic
coordinate fixes a standard edge and realizes any unitary determinant,
so adjustment of determinant gives the asserted \(H(k)\)-orbits.
\end{proof}

\subsection{The connected integral models}\label{sec:model}
Use the lattice of \(o\) and its dual for the order at infinity.
Together with the paired finite orders these give an involution-stable
order sheaf. Indeed the lattices in its generic fibre agree with a
common model off a finite set, so imposing the indicated lattices at
the remaining places glues them on the curve. Take the unitary units
and their reduced-norm-one subgroup. Their local structure can be
checked after strict unramified base change, which exchanges two
linear factors by the adjoint and leaves a single linear group
as the unitary group. The constant quadratic cover is étale also
in characteristic two. At zero we take the full endomorphism order
of the self-dual lattice, giving a single block in both characteristics.

The resulting linear orders preserve lattice chains of block sizes
\(4\) at ordinary places, \(1,1,1,1\) at a mark and \(1,3\) at
infinity, up to cyclic order. At a mark the four idempotents of the
unramified quartic are cycled by \(\bbU\) or \(\bbU^{-1}\) with
one uniformizer in the wraparound entry. These idempotents and
the shift generate the chain order. The two jumps at infinity are
the lengths of the two successive residual spaces. The unit locus
is open in the order. Modulo its radical the special fibre has one
general linear group per block with connected unipotent kernel.
Product determinant one on the blocks is connected, and differentiation
in one diagonal entry proves smoothness of the norm-one model.

The strict integral points fix each lattice in the chain. In the
split general linear group the kernel of determinant valuation
turns the pointwise facet fixer into this lattice fixer. For the
special linear group the determinant condition is automatic.
By \cite[Definition 1 and Proposition 3]{HR} these are the connected
parahorics. Recovery from strict integral points and descent
\cite[II, 5.1.8--9 and 5.2.6]{BT} identify the smooth models over
the base rings. This gives smooth affine models on \(\mathbf P^1\)
with connected geometric fibres and parahoric completions in the
sense of \cite[Definition 1.18]{Ri}. In particular the type-one
unitary compact is the full \(P\), and the corresponding linear
compact fixes both lattices.

\subsection{Compactness and the quotient graphs}
We give a compactness argument that will also apply to the comparison
group and to a quaternion group below. For a division algebra \(D'\)
of degree \(n\) on a rational function field, take a coherent order
\(\mathcal D\). For an invertible adèle \(g\) first reduce
\(\deg\Nrd g\) to \(\{0,\ldots,n-1\}\) modulo a scalar idèle of degree
one. The bundle with lattices \(\mathcal D_w g_w^{-1}\) has degree
\(\deg\mathcal D+n\deg\Nrd g\) by the determinant of right
multiplication. A single sufficiently large twist at a rational point
supplies a nonzero rational section \(x\) by Riemann--Roch. Division
makes \(x\) invertible. Now \(xg\) lies in a fixed additive compact.
Its norm has bounded degree and fixed lower valuation bounds, zero
almost everywhere. Only finitely many norm divisors are possible.
Consequently these elements lie in a compact of the invertible
adèles, being order units off a fixed finite set.

For \(G,H\) the norm degree is already zero, as it is for the
norm-one group of a quaternion algebra. In the unitary case record
\(xx^*=(xg)(xg)^*\) and for \(H\) also \(\Nrd x=\Nrd(xg)\).
For quaternion norm one record just the latter. These rational
quantities in compact sets take only finitely many values by
discreteness. For each tuple choose one representative \(x_0\).
Then \(x_0^{-1}x\) lies in the required rational group and
\(x_0^{-1}xg\) stays in a fixed compact. This proves compactness of
the adelic quotients in all three cases.

\begin{proposition}\label{prop:lower}
For \(h\ge1\) both graphs are finite connected bipartite regular
graphs of degree \(d\), with no loops or multiple edges. Moreover,
\[
             \girth(X_h)\ge4h,\qquad \girth(Y_h)\ge4h+24 .
\]
\end{proposition}
\begin{proof}
Use the full fixers of a type-one vertex and an adjacent type-three
vertex for the two shores, and their intersection for edges.
For each type the vertex orbits are the double classes for \(H\)
with a representative of finite coordinate one. The right compact
is the finite level intersected with \(H\) times the corresponding
vertex fixer in \(H(k)\). Thus the sets are finite by compactness.
The same reasoning at depth zero gives cocompactness of
\(\Gamma_{000}\) in \(H(k)\), with discreteness following from
adelic discreteness and the compact finite conditions. Return now to \(h\ge1\).
Stabilizers in either graph group are finite by discreteness and compact
local conditions. They inject at \(s\) into a pro-\(p\) group,
and \((\gamma-1)^{p^r}=0\) implies \(\gamma=1\) by division.
The actions are therefore free and type preserving. The set of incident edges, or star, at
a tree vertex maps bijectively to the star of its orbit, since
two lifts through that vertex differ by a stabilizer. The tree is connected and the types descend, giving a connected
bipartite quotient, regular initially with edge multiplicity.

Lift a nonempty closed nonbacktracking walk of length \(2r\)
from type one, allowing in particular the circuit formed by two
distinct parallel edges. Its endpoints are \(\Lambda,\gamma\Lambda\)
with \(\gamma\ne1\), since the lift is a geodesic. Write
\(\Lambda_0=\Lambda,\ldots,\Lambda_r=\gamma\Lambda\)
for its type-one lattices and \(L_i=\sum_{j=0}^i\Lambda_j\).
The common type-three neighbor of \(\Lambda_{i-1},\Lambda_i\)
is contained in \(\Lambda_i\cap L_{i-1}\) and has colength one
in \(\Lambda_i\). Hence each \(L_i/L_{i-1}\) has length at most
one, giving \(\operatorname{length}(L'/\Lambda)\le r\)
for \(L'=L_r\). As
\((\gamma-1)\Lambda\subseteq L'\), we obtain
\[
          v_\infty\Nrd(\gamma-1)\ge-r .
\]
This norm is nonzero by division and integral at every finite place.
At a mark of depth \(i\) it has valuation at least \(i\) at both
mates by the definition of \(v_D\) and inverse adjoint. The two
mates at \(s\) and the place at infinity each have degree one over
the constants of \(E\). The product formula gives \(r\ge2h\)
on \(X_h\), and \(r\ge2h+12\) on \(Y_h\) using also the four
degree-three places. Even at \(h=1\) this excludes two-edge cycles.
Types exclude loops.
\end{proof}

\section{Approximation, indices and the cover}\label{sec:cover}

We need simultaneous control of the compact division factors, first
for the size of the cover and later to construct an element of
\(\Gamma_{h00}\) with small translation length.

\begin{lemma}\label{lem:approx}
For \(H\) omit the place at infinity. For the norm-one group \(B^1\)
of a quaternion division algebra on a rational function field omit
one split place. In each case rational points are dense in the
restricted product away from the omitted place.
\end{lemma}
\begin{proof}
We invoke strong approximation \cite[Theorem 3.1]{SA} for
absolutely almost simple simply connected groups over global
function fields, off one noncompact place. The two groups have
types \(A_3,A_1\), respectively. In the first case the hyperbolic
plane at infinity gives a noncompact split torus. In the second
the omitted group is \(\SL_2\). We use density in the entire
restricted product, including its compact division factors.
\end{proof}

\begin{proposition}\label{prop:indices}
Put \(c_6=(q^{24}-1)/(q^6-1)\). Then \(p_h:Y_h\to X_h\) is a
regular cover with deck group \((\Z/c_6\Z)^2\). Furthermore,
\begin{equation}\label{eq:size}
   \frac{N_h}{N_1}=q^{8(h-1)-2\lfloor(h-1)/4\rfloor},\qquad
   \log_{q^3} N_h=\tfrac52 h+O_q(1).
\end{equation}
\end{proposition}
\begin{proof}
At a mark of residue size \(Q\), the residue units and additive
radical layers give
\([U_0:U_i]=(Q^4-1)Q^{4(i-1)}\) for \(i\ge1\).
Every characteristic root of \(z\in\PP_w^i\) has valuation
at least \(i/4\) by uniqueness of the extension of valuation on the
field generated by \(z\), counting multiplicities. Hence
\[
 \Nrd(U_i)=1+\pi_v^{\lceil i/4\rceil}\OO_v .
\]
Indeed the coefficient valuations give containment, and the
unramified quartic subfield realizes the reverse inclusion by
successive trace lifting. It also realizes every residue norm.
Dividing by the norm index gives
\begin{equation}\label{eq:index}
 [J_0:J_i]=I_i(Q):=
 \frac{Q^4-1}{Q-1}\,Q^{4(i-1)-\lfloor(i-1)/4\rfloor}.
\end{equation}

By Lemma~\ref{lem:approx} simultaneous reduction at the auxiliaries
maps \(\Gamma_{h00}\) onto the product of their two residue norm
kernels, with kernel \(\Gamma_{h11}\). Each kernel in the residue
field is cyclic of order \(c_6\). At either vertex type the two star
bijections from Proposition~\ref{prop:lower} give a local bijection
for \(p_h\). Freeness makes each fibre a torsor for this quotient
group. It acts by deck transformations and exhausts them since a
deck transformation of a connected cover is determined by one image.
The same approximation at \(s\) gives
\(N_h/N_1=I_h(q^2)/I_1(q^2)\) by freeness at positive depth. Taking logarithms of that ratio
has linear coefficient \((8-2/4)/3=5/2\). For fixed \(q\)
the initial order is a constant. In fact different coherent full
lattices for the same marked algebra and form give conjugate levels
by the finite transport argument in Lemma~\ref{lem:fit}, and the
remaining choices of marks and their mates are finite.
This proves \eqref{eq:size}.
\end{proof}

With counting measure the map
\begin{equation}\label{eq:pull}
  \mathcal U_h f=c_6^{-1} f\circ p_h,\qquad
  \mathcal U_h^*\mathcal U_h=I,\qquad
  A_{Y_h}\mathcal U_h=\mathcal U_h A_{X_h}
\end{equation}
is an isometric intertwiner by fibre counting and the neighbor
bijections. It embeds every downstairs eigenspace, including those
inherited from lower levels. To bound girth from below one must
allow that a downstairs cycle can lift to an open path. The
determinant argument above works directly on the downstairs graph.

\section{One embedding for all levels}\label{app:placement}

We fit a quaternion centralizer to the orders in
Section~\ref{sec:orders}. This gives one placement for all the
trace polynomials used below and in Appendix~\ref{app:bounds}.
The construction uses the strategy of \cite[\S8]{DA}.
Let \(F'=\F_q(u)\) with
\(T=u-1/u\) for odd \(p\) and \(T=c_2(u+1/u)\) for \(p=2\).
In the latter case \(w_0=1/(u+1)\) satisfies \(w_0^2+w_0=c_2/T\).
The separable quadratic \(F'/F\) splits over infinity, at
\(p_1=\infty\) and \(p_2=0\) on the \(u\)-line. The second
residue condition makes all three marks inert, by the quadratic
discriminant or the Artin--Schreier trace. Their pullbacks
\(u^{\deg P}P(T)\) for \(P=s,\ma,\mb\) are therefore irreducible
up to constants. Write \(S,A_1,A_2\) for them and their places.

We use three general arithmetic inputs. First we use local Brauer
invariants, global Brauer
injectivity, existence for even quaternion ramification sets and
the separable quadratic embedding criterion, together with
Skolem--Noether and double centralization
\cite[7.7.1, 7.7.8, 13.3.11, 13.4.3--4, 14.6.1, 14.6.7,
Remark 14.6.10 and (14.6.11)]{Voight}.
Second, Harder \mbox{\cite[Satz A]{Harder}} gives trivial first
Galois cohomology for simply connected semisimple groups over
global function fields. Third, we use Lemma~\ref{lem:approx} on strong approximation
\mbox{\cite[Theorem 3.1]{SA}}. For an absolutely almost simple
simply connected group over such a field, rational points are
dense in the restricted product off a place with noncompact group. These last two inputs apply to \(H\)
of type \(A_3\) and to the quaternion norm-one group of type \(A_1\)
below. The omitted factors will be \(H(F_\infty)\) of Witt index
one and \(\SL_2(F'_{p_1})\), respectively.

\begin{lemma}\label{lem:fit}
For every admissible triple there is a quaternion algebra \(B/F'\)
ramified exactly at \(S,A_1,A_2,p_2\) and an embedding
\(B^1(F')\hookrightarrow H(F)\) of its reduced-norm-one group
with the following properties. There are coherent maximal orders
\(\mathcal B_w\) of \(B\) such that for each finite \(v\) of \(F\)
the local map takes the entire product
\(\prod_{w\mid v}\mathcal B_w^1\) into the depth-zero compact.
Here the superscript denotes reduced norm one.
At a mark \(v\), let \(w\) be its unique prolongation to \(F'\).
The radical valuation of \(y-1\) at either mate is
\(2v_w(\Nrd_B(y-1))\) for \(1\ne y\in B^1(F'_w)\).
At infinity the two blocks are respectively hyperbolic and anisotropic.
\end{lemma}
\begin{proof}
We first identify the centralizer.

Let \(E'=EF'\), and take \(B/F'\) ramified exactly at
\(S,A_1,A_2,p_2\). Over \(E'\) the marked local
algebras of \(D\) become two by two matrices over division
quaternions. Indeed the unramified quadratic extension at a
marked mate embeds in the unramified quartic of the presentation.
Its centralizer is generated by the quartic field and the square
of the shift. This is a quaternion division algebra over the
quadratic field, since the squared shift has square of odd
central valuation. The scalar extension acts by left and right
multiplication on the original division algebra, of right rank
two over this centralizer. Simplicity and dimension identify
the extension with its endomorphism algebra. The even-degree places \(S,A_1,A_2\)
split in \(E'/F'\), retaining each half of \(B\), while the half
at \(p_2\) dies by local degree two. All other invariants vanish.
Hence \(B_{E'}=B\otimes_{F'} E'\) is division and
\(D\otimes_E E'\simeq M_2(B_{E'})\). A simple left module has
\(E'\)-dimension eight and thus \(D\)-rank one. The commuting
action embeds \(E'\) in \(D^{\mathrm{op}}\), hence also in \(D\)
since \(E'\) is commutative. The centralizer \(C_D(E')\) has
degree two and Brauer class \([B_{E'}]\) over \(E'\). Identify it
with \(B_{E'}\). On it take
\(\vartheta=\text{quaternion conjugation}\otimes\mathrm{bar}\),
where bar fixes \(F'\).

\paragraph{Matching the original involution.}

On \(C_D(E')\) compare the inclusion with \(z\mapsto\vartheta(z)^*\).
Skolem--Noether gives \(l\in D^\times\) with
\(lz=\vartheta(z)^*l\). Taking adjoints after replacing \(z\) by
\(\vartheta(z)\) shows that \(l^*\) satisfies the same equations.
For some \(\rho\in E\),
\(c=\rho l+(\rho l)^*\ne0\). If \(\rho=1\) fails, a nonfixed scalar
works, even in characteristic two. By division \(c\) is invertible.
The twisted adjoint \(c^{-1}(*)c\) restricts to \(\vartheta\).

We show that \(g^*g=c\) is locally soluble. At split pairs use
exchange. At nonsplit places compare the fixed form with the form
obtained by inserting \(c\) in one argument. Over a splitting field
the two embeddings of \(E'/E\) have multiplicity two each by the
two matrix factors of the centralizer. At finite inert base places
all branches of \(B\) split, and the twisted adjoint exchanges the
two diagonal matrix idempotents on each branch. In a split quaternion
matrix algebra these are the two diagonal units interchanged
by adjugation. Their sums over the branches give complementary
totally isotropic halves. At infinity the two
central idempotents are self-adjoint, giving orthogonal binary
planes. On determinant-one matrices adjugate is inverse. Thus the
special unitary groups of those planes consist precisely of the
norm-one elements of \(B_{p_i}\), by descent under adjugate
composed with \(\vartheta\). The first group is split and the second
compact. The planes are respectively hyperbolic and anisotropic.
This recovers the original isometry class in every case by
determinant parity.

The norm maps \(G\to\mathrm U_1(E/F)\) and
\(B^\times\to\mathbf G_m\) are smooth surjections, since after
separable splitting they are ordinary determinants in ranks four
and two. The fibre of \(g^*g=c\) is a left \(G\)-torsor. Under reduced norm
\(\delta:G\to\mathrm U_1(E/F)\) its class goes to a locally trivial
element of \(F^\times/\Nm_{E/F}E^\times\), by Hilbert 90.
Such an element is trivial. Odd-degree valuations are even,
even-degree monic primes are norms of mates, and constants are
norms, so factorization in \(\F_q(T)\) suffices. Exactness for
the norm sequence and Harder's theorem for \(H=\ker\delta\) now
give a rational \(g\). Conjugating by \(g\) realizes \(\vartheta\)
under the original \(*\), since \(z^*c=c\vartheta(z)\).
The identity
\(\Nrd_{D/E}(z)=\Nm_{E'/E}\Nrd_{B_{E'}/E'}(z)\) on the
centralizer gives \(B^1(F')=\SL_1(B)(F')\subset H(F)\).

\paragraph{Fitting the finite lattices once.}

Start with coherent maximal orders of \(B\). At almost all finite
places their norm-one units preserve the chosen lattices, by
clearing denominators in the embedding. At an unmarked split base
place \(v\), use the first mate. The branch modules are \((F'_w)^2\),
one per \(w\mid v\), by matrix units and multiplicity two.
A linear map takes the sum of coordinate lattices to the fixed
one. Inverse adjoint handles the other mate.

At an inert finite place, the module on a branch is \(R^2\) with
\(R=F'_w\otimes_{F_v}E_v\), including when \(R\) is a product.
The branches are orthogonal. With the form linear in its first
argument its restriction is
\[
 \Tr_{R/E_v}\left(\eta x^t
 \begin{pmatrix}0&1\\-1&0\end{pmatrix}\bar y\right),
 \qquad \eta\in R^\times,\quad\bar\eta=-\eta.
\]
Indeed the scalar adjoint and trace duality give a matrix over \(R\).
The adjoints of the diagonal matrix units force zero diagonal, and
those of the other units force opposite off-diagonal entries.
Hermitian symmetry gives the condition on \(\eta\).

Choose a trace-zero unit \(\epsilon\) of \(E_v\), possibly one
in characteristic two, and an inverse different generator \(d_w\)
for \(F'_w/F_v\). Scale the second basis vector by
\(\epsilon d_w/\eta\in (F'_w)^\times\), choosing the branch order in
this basis. The scalar is now \(\epsilon d_w\), so the coordinate
lattice over \(\OO_w\otimes_{\OO_v}\OO_{E_v}\) is self-dual by
base change of the trace pairing. It is stable under
\(\SL_2(\OO_w)\). Take \(d_w=1\) when unramified and
\(1/(2u-T)\) at tame ramification. At wild zero, \(z=Tw_0\)
in the original Artin--Schreier coordinate \(w_0=1/(u+1)\)
satisfies the Eisenstein equation \(z^2+Tz+c_2T=0\).
The trace matrix on \(1,z\) divided by \(T\) is
\(\left(\begin{smallmatrix}0&1\\1&T\end{smallmatrix}\right)\),
so \(d_w=1/T\) works. The sum of the self-dual lattices is
integrally isometric to the prescribed one by splitting off unit
lines using the residue trace pairing and unit norm surjectivity.
At odd zero this uses the full lattice stabilizer.

For each finite \(v\) choose a transporter \(k_v\in G(F_v)\)
to the target lattice, initially one at the marks and almost
everywhere. Write \(C_v\) for the fixed depth-zero compact.
The valuations of \(\delta(k_v)\) are opposite at split pairs and
zero elsewhere. A product \(t_*\) of powers of monic mate ratios
\(P/\bar P\) realizes these valuations in \(\mathrm U_1(E/F)(F)\).
The image \(\delta(C_v)\) contains every torus unit, using one
diagonal entry, a unit line or unramified maximal subfield norms
at the marks. Multiply \(k_v\) on the left by compact elements to
make \(\delta(k_v)=t_*\) everywhere finite. The tuple remains integral
almost everywhere.

By Harder's theorem applied to the \(H\)-torsor lift \(t_*\)
to \(g_0\in G(F)\). Strong approximation off infinity gives a
single \(r_*\in H(F)\) in the open product
\[
      \prod_{v<\infty}(C_v\cap H(F_v))\, k_v g_0^{-1}.
\]
It has standard compact factors almost everywhere.
Conjugation by \(r_*g_0\) fits the products of order units of
norm one on all finite branches simultaneously. Inner conjugation
preserves every radical power at the division mates. This same argument transports any two coherent
choices of the full finite lattice systems into each other. At a split
unmarked place the linear group is transitive on lattices, and at
an inert one all the self-dual lattices are integrally isometric.
This finishes the choice of the embedding, called fitted below. At each marked first mate
the extension of centres from \(E\) to \(E'\) is unramified
quadratic. The centralizer norm formula applied to \(y-1\)
therefore doubles \(v_w(\Nrd_B(y-1))\). At the other mate
inverse adjoint gives the same value, since
\(y^{-1}-1=-y^{-1}(y-1)\) and \(y\) has reduced norm one.
\end{proof}

\subsection{Placing a root in the fixed subgroup}

\begin{lemma}\label{lem:root}
For a nonconstant \(x\in\F_q[u]\) suppose that
\begin{equation}\label{eq:fourfields}
 Z^2-(2+x)Z+1\text{ is irreducible over }F'_w
                 \qquad(w=S,A_1,A_2,p_2).
\end{equation}
Then the fixed subgroup contains a root \(\gamma\) meeting
all finite conditions of depth zero. Its three exact depths are
\(2v_S(x),2v_{A_1}(x),2v_{A_2}(x)\), and its translation length is
\(2\deg x\).
\end{lemma}
\begin{proof}
The polynomial is separable since \(x\) is nonconstant.
Its quadratic field embeds in \(B\) by the criterion
that no ramified place split \cite[14.6.7]{Voight}.
A root \(y\) has norm one and \(\Nrd_B(y-1)=-x\).
At each finite split place of \(B\) the integral matrix
\(\left(\begin{smallmatrix}1&1\\ x&1+x\end{smallmatrix}\right)\)
has that separable characteristic polynomial and determinant one,
so is conjugate to \(y\). The conjugator need not have determinant
one. For example, let \(C\) be an integral regular matrix of
a norm-one generator of the unramified quadratic extension and
\(d=\operatorname{diag}(\pi_w,1)\). Every map conjugating
\(dCd^{-1}\) to \(C\) has the form \(zd^{-1}\) with \(z\) in
the quadratic centralizer. Its determinant has odd valuation
because quadratic norms here have even valuation.

For \(w\ne p_1\), choose \(b_w\in B_w^\times\) carrying \(y\)
into the order units, taking one at division places and almost
everywhere. Prescribe \(v_w(a)=v_w(\Nrd_B b_w)\) off \(p_1\)
by one \(a\in (F')^\times\), possible by rationality of \(F'\) and
\(p_1\). Lift \(a=\Nrd_B b\) by Harder's theorem for \(B^1\).
Choose order units \(d'_w\) of norm \(a/\Nrd_B b_w\), using
diagonal matrices or an unramified quadratic subfield. Then
\(d'_w b_w b^{-1}\) has norm one. By strong approximation off
\(p_1\), choose \(h_0\in B^1(F')\) belonging at every \(w\ne p_1\)
to \(\mathcal B_w^1 d'_w b_w b^{-1}\).
These open cosets equal \(\mathcal B_w^1\) almost everywhere and the
conditions include \(p_2\). Thus
\(h_0 b\in\mathcal B_w^\times b_w\) everywhere off \(p_1\).
Conjugation by \(h_0 b\) puts the element in all the prescribed
orders while keeping the subgroup fixed. The coset assertion
holds for any family \(b_w\) of local invertible elements that are
order units almost everywhere.

For the resulting \(\gamma\), the unramified quadratic centre
norm at the marks gives
\[
    v_D(\gamma-1)=2v_w(\Nrd_B(y-1))=2v_w(x)
                       \qquad (w=S,A_1,A_2).
\]
The other mates agree by inverse adjoint. At \(p_1\) the two
width-one Newton segments give roots in \(k\) of valuations
\(\pm\deg x\). Their eigenlines are isotropic by unitarity and
pair nontrivially. The \(p_2\) action preserves the integral-norm
lattice of the anisotropic plane. Thus \eqref{eq:axis} in this
Witt basis gives translation length \(2\deg x\) in single edges.
The distance moved along this invariant line is minimal, since
nearest-point projection to the line in a tree is equivariant
and does not increase distances. For any level containing \(\gamma\)
with free action, the projected segment is a cyclically reduced
walk by the star bijections. It contains a cycle no longer than
the segment.
\end{proof}

\section{Exact girth on a progression of levels}\label{sec:sharp}

Keep the four-place embedding of Section~\ref{app:placement}, with
\(F'=\F_q(u)\), \(p_1=\infty\), \(p_2=0\). For a monic base
prime \(P\) the pullback is \(u^{\deg P}P(T)\), with
\(T=u-u^{-1}\) in odd characteristic and \(T=c_2(u+u^{-1})\)
in characteristic two. Write \(S,A_1,A_2\) for the pullbacks
of \(s,\ma,\mb\). They have degrees \(4,12,12\). In particular
we retain the scalar in the pullback even when it is not monic.

\begin{theorem}\label{th:progressions}
For every prime power \(q=p^\nu\), choose \(s\) satisfying the two
residue conditions, with \(c_1,c_2\) fixed in characteristic two.
For every such choice there are distinct admissible
degree-six primes \(\ma,\mb\) and a single fitted embedding for which
\[
 \girth(X_{2r})=8r,\qquad
 r=r_0+m_q n,\quad n=0,1,2,\ldots,\qquad
 r_0=\begin{cases}3&q=2,\\1&q>2.\end{cases}
\]
Here \(m_q=(q^{12}-1)/\gcd(2,q-1)\). The witnesses have trace \(2+\lambda S^r\) in the quaternion algebra,
with a single \(\lambda\in\F_q^\times\). In odd characteristic take
\(\lambda=-4\). In characteristic two any \(\lambda\) with
\(\Tr_{\F_q/\F_2}(1/(\lambda c_2^2))=1\) works with a suitable
choice of the two primes.
\end{theorem}

\subsection{The minimum in the quaternion subgroup}

For fixed admissible data put \(P_x(Z)=Z^2-(2+x)Z+1\).
The four-place criterion for the fitted quaternion subgroup and three
exact-girth progressions for \(q=2,3,5\) appear in \cite{Three}.
We give the argument for equality at depth \(2r\), for \(r\ge1\).

\begin{lemma}\label{lem:monomial}
The intersection of the fitted \(B^1(F')\) with \(\Gamma_{2r,0,0}\)
contains a translation of length \(8r\) if and only if
\(x=\lambda S^r\) satisfies \eqref{eq:fourfields} for some
\(\lambda\in\F_q^\times\). No nonidentity element of the intersection
has smaller length.
\end{lemma}
\begin{proof}
For a nonidentity element \(y\) put \(x=\operatorname{Trd}_B(y)-2\),
where \(\operatorname{Trd}\) denotes reduced trace. Then
\(\Nrd_B(y-1)=-x\ne0\) by division. At finite places the ambient
reduced characteristic polynomial is integral by the order conditions.
Over a splitting field its roots include the binary roots on each
branch, by the two centralizer blocks. Their sums are integral on
every branch. At \(p_2\) a norm-one element of the local division
algebra is integral as well. Thus \(x\in\F_q[u]\). The valuation
identity \(v_D(y-1)=2v_S(x)\) at the moving mark gives \(S^r\mid x\).
Hence \(x\) is nonconstant and \(P_x\) separable, including in
characteristic two. A split polynomial at a division place would
force \(y\) to be scalar there, contradicting separability of its
reduced characteristic polynomial. The axis calculation gives length
\(2\deg x\ge8r\), with equality only for the stated monomials.
Conversely the placement of a root under \eqref{eq:fourfields}
gives precisely that length and moving depth \(2r\).
\end{proof}

\begin{proposition}\label{prop:period}
Let \(x=\lambda S^r\), and at \(w=p_2,A_1,A_2\) let \(v\) be
the image of \(x\) in the residue field \(k_w\). It is nonzero.
The following tests together are equivalent to \eqref{eq:fourfields}.
\begin{itemize}
\item For odd \(p\), require odd \(r\) and, at each of the three
unit places, either \(v=-4\) or \(v(v+4)\) nonsquare in \(k_w\).
\item For \(p=2\), allow every \(r\) at \(S\) and require
\(\Tr_{k_w/\F_2}(1/v)=1\) at each unit place.
\end{itemize}
For fixed data the set of passing scalars depends only on \(r\bmod m_q\).
\end{proposition}
\begin{proof}
In odd characteristic put \(s(T)=T^2+aT+b\). A root \(\omega\)
is nonsquare in \(\F_{q^2}\), so its norm \(b\) is nonsquare in
\(\F_q\). Also \(a\ne0\), since otherwise \(\omega^2+4\) belongs to
\(\F_q\) and cannot be nonsquare in \(\F_{q^2}\). We have
\[
 S=u^4+a u^3+(b-2)u^2-au+1.
\]
At \(S\) the discriminant \(x(x+4)\) has order \(r\) and unit
residue \(4\lambda\) in the parameter \(S\). This residue is square
in \(\F_{q^4}\). The odd-order obstruction and Hensel's lemma give
the assertion there and the unit test away from \(v=-4\).

When \(v=-4\), write \(r=p^j m\), \(p\nmid m\), and
\(\lambda=\mu^{p^j}\) in \(\F_q\). Then
\[
                 x+4=(\mu S^m+4)^{p^j}.
\]
The inner zero is simple. Indeed \(S'(0)=-a\ne0\), and neither
degree-twelve prime divides the nonzero polynomial \(S'\) of degree
at most three. Also \(m\mu S^{m-1}\) is a unit. Thus the order of
the discriminant is exactly \(p^j\), which is odd.

In characteristic two the substitution \(Z=xY\) gives the
Artin--Schreier class of \(1/x^2\), equal to that of \(1/x\)
modulo the image of \(z\mapsto z^2+z\). Write \(r=2^jm\) with
\(m\) odd and \(\lambda=\mu^{2^j}\). Repeatedly removing squares
gives the class of \(1/(\mu S^m)\). Its odd pole at \(S\) precludes
a solution, since every pole of \(z^2+z\) has even order.
At a unit place a solution must be integral. The residual
Artin--Schreier equation is soluble exactly at trace zero, and
every residual solution lifts by the unit derivative.

At these places \(S^{q^{12}-1}\) reduces to one since the
three residue degrees are \(1,12,12\). This step
preserves parity for odd \(q\).
In fact one can use the period
\begin{equation}\label{eq:shortperiod}
                  m_q=\frac{q^{12}-1}{\gcd(2,q-1)} .
\end{equation}
For odd \(q\), at an auxiliary root \(\alpha\) above \(t\) one has
\(S(\alpha)=\alpha^2s(t)\), a square since
\(\F_{q^6}^\times\) consists of squares in \(\F_{q^{12}}\).
Also \(S(0)=1\) and \(m_q\) is even. Thus the tests persist under
this shorter step.
\end{proof}

For a particular pair of sextics the period may be shortened
further. Take the least common multiple of the three orders of
\(S\bmod w\) at \(p_2,A_1,A_2\), including \(2\) in the list
when \(p\ne2\). This period divides \(m_q\). For each representative
intersect the three
sets of passing scalars and impose the condition at \(S\).
Failure excludes this length inside the subgroup only.

\subsection{Counting the two base primes}

Put \(R=q^6\). We count \(t\in\F_R\) of degree six. The original two
conditions are imposed on \(t\) in this field. The second makes
the two solutions \(\alpha\) of \(T(\alpha)=t\) conjugate over
\(\F_R\) in \(\F_{R^2}\). Each solution has degree twelve over
\(\F_q\) since it generates a field containing \(t\). As \(t\)
runs over its six conjugates, the twelve solutions form a single
orbit. Thus we need at least twelve successful \emph{base} elements.
All tests below are invariant under \(q\)-Frobenius.

We use the smooth-curve Hasse--Weil bound in the trivial-extension
case of \cite[Corollary 1.3]{Ko}. A smooth projective geometrically
connected curve of genus \(g\) over \(\F_R\) has point count within
\(2gq^3\) of \(R+1\). For a separable double cover of the projective
line the number of rational points in a rational fibre minus one is
between \(-1\) and \(1\). On the unramified locus this difference
is the corresponding quadratic or additive sign. Restricting the
sum to a common open set therefore costs at most one per deleted
rational point of the base, also for a normalized cover.

\paragraph{Odd characteristic.}
Take \(r=1\) and \(\lambda=-4\). At \(p_2\) the function \(x+4\)
has a simple zero. At a prospective auxiliary, write \(v_0=s(t)\).
The conjugate of \(\alpha\) is \(-1/\alpha\), so the norm of
\(x=-4\alpha^2v_0\) to \(\F_R\) is \(16v_0^2\), a nonzero square
for \(t\) of degree six. The other factor has norm
\begin{align*}
 \Nm_{\F_{R^2}/\F_R}(x+4)
 &=16\bigl(v_0^2-(t^2+2)v_0+1\bigr)=16 C(t),\\
 C(t)&=s(t)(at+b-2)+1 .
\end{align*}
The quadratic character upstairs equals that of the norm by
exponentiation. We therefore seek three negative character values on
\[
                         t,\qquad t^2+4,\qquad C(t).
\]
The first two are the original tests. The third is now a cubic,
with \(C(0)=(b-1)^2\ne0\). No nonempty subproduct is a square over
\(\overline{\F}_q(t)\). A product containing \(t\) has odd order
at zero. Otherwise a product containing \(C\) has odd degree, and
\(t^2+4\) alone has simple roots. This argument allows repeated
roots of \(C\) and roots shared with \(t^2+4\).

Delete infinity and all roots of the three factors, leaving at least
\(R-6\) rational points. For the quadratic character \(\chi\) of
\(\F_R\) the indicator on this open set is
\[
        \tfrac18(1-\chi(t))(1-\chi(t^2+4))(1-\chi(C(t))).
\]
For a nonempty subproduct of degree \(d\), normalize the double cover
obtained by adjoining its square root. Geometric connectedness follows
from the nonsquare test. Removing square factors leaves a squarefree
part of degree \(e\le d\). Its roots and, for odd \(e\), infinity
are exactly the branch points. Riemann--Hurwitz gives
\(2g=2\lfloor(e-1)/2\rfloor\). For the seven degrees
\(1,2,3,3,4,5,6\) the bounds on \(2g\) sum to \(14\).
Each sum costs at most seven further units at the deleted points.
Elements of degree one or three already fail the first sign, since
\(\F_{q^3}^\times\) consists of squares in \(\F_R\).
Removing at most \(q^2\) remaining elements of smaller degree gives
at least
\begin{equation}\label{eq:oddcount}
            \frac{q^6-14q^3-55}{8}-q^2
\end{equation}
successful degree-six elements. This is \(28\) at \(q=3\) and
increases for \(q\ge3\), as is seen by differentiation.

\paragraph{Characteristic two.}
Here \(S(0)=c_2^2\). Choose \(\lambda\) as in the theorem, possible
by surjectivity of the absolute trace. This fixes \(p_2\) at \(r=1\).
The conjugate of \(\alpha\) is now \(1/\alpha\). At \(r=1\)
\[
 \Tr_{\F_{R^2}/\F_R}(1/x)
   =\frac{\alpha^2+\alpha^{-2}}{\lambda s(t)}
   =\frac{t^2}{\lambda c_2^2s(t)} .
\]
Thus by transitivity of trace the three functions to test over
\(\F_R\) are
\[
       f_1=c_1t,\qquad f_2=c_2/t,\qquad
       f_3=t^2/(\lambda c_2^2s(t)).
\]
Keep the same \(c_1,c_2,\lambda\) throughout. Their pole sets are
respectively infinity, zero and the two simple nonzero roots of \(s\).
All poles are simple, even for the third function with its square
numerator. Every nonempty sum \(f\) has a simple pole and hence is
geometrically nontrivial modulo Artin--Schreier differences.

On deleting those four points the indicator is
\(\frac18\prod_{i=1}^3(1-(-1)^{\Tr_{\F_R/\F_2}(f_i)})\).
The normalized cover \(Y^2+Y=f\) with \(D_f\) simple poles has
genus \(D_f-1\). Indeed at a pole the ramification index is two
by valuation, \(1/Y\) is a uniformizer and its difference from
\(1/(Y+1)\) has valuation two. Thus the different exponent is two,
with no ramification elsewhere, and Riemann--Hurwitz applies.
For \(D_f=1,1,2,2,3,3,4\) the sum of \(2g\) is \(18\).
Charge at most four deleted points in each of the seven sums.
The first absolute trace vanishes on \(\F_{q^3}\) by repetition.
After excluding \(\F_{q^2}\) as well, the count is at least
\begin{equation}\label{eq:evencount}
             \frac{q^6-18q^3-31}{8}-q^2 .
\end{equation}
This exceeds \(12\) at \(q=4\) and increases for \(q\ge4\).

\subsection{The binary case and the exact cycle}

For \(q=2\) we necessarily have \(s=T^2+T+1\) and
\(c_1=c_2=\lambda=1\). Both initial traces at \(s\) are one.
A monic sextic with the two prescribed traces and nonzero constant
has coefficients one at degrees \(0,1,5,6\), by the trace of a root
and of its inverse. To avoid a root at one, its remaining three
coefficients must have odd sum. The choice with only degree three
present is divisible by \(T^2+T+1\). The choice with all three
present is divisible by \(T^3+T+1\). The other two polynomials are
\[
             P=T^6+T^5+T^4+T+1,\qquad
             Q=T^6+T^5+T^2+T+1 .
\]
Their remainders modulo \(T^2+T+1,T^3+T+1,T^3+T^2+1\) are
\((T+1,T^2+T+1,1)\) and \((T,T^2+1,T)\), respectively.
These exhaust possible irreducible factors of degrees two and three,
so both sextics are irreducible.

At \(r=3\), the relative trace of \(1/x\) is
\((t^6+t^2)/s(t)^3\), since
\(\alpha^3+\alpha^{-3}=t^3+t\). For \(t=T\bmod P\) or \(T\bmod Q\)
the following are reductions in the indicated sextic field.
The last column lists the absolute traces of \(1,t,\ldots,t^5\).
\[
\begin{array}{c@{\qquad}c@{\qquad}c@{\qquad}c}
 &t^2/s(t)&(t^6+t^2)/s(t)^3&\text{traces}\\ \hline
 P&t^4+1&t^5+t^4+t^3+t^2+t&(0,1,1,0,1,0)\\
 Q&t^5+t^3+t^2+t&t^3+t^2+t+1&(0,1,1,1,1,1)
\end{array}
\]
The reductions follow by multiplying back by the denominators and
the traces by summing six successive Frobenius conjugates.
Thus \(r=1\) works at just one prime and \(r=3\) works at both.
At zero the unit remains one.

\begin{proof}[Proof of Theorem~\ref{th:progressions}]
After choosing \(s\) and the indicated \(\lambda\), for \(q>2\)
take any two distinct orbits counted in
\eqref{eq:oddcount} or \eqref{eq:evencount}, and take their minimal
polynomials. For \(q=2\) use \(P,Q\). These prescriptions are
effective by enumeration in \(\F_{q^6}\). Only now choose
the mates, cyclic algebra, involution and full lattice conditions
of Section~\ref{sec:data} and the embedding of Lemma~\ref{lem:fit}.
Keep these choices throughout. The initial scalar
passes at all four places and the period \eqref{eq:shortperiod} preserves
it along the stated progression. Lemma~\ref{lem:monomial} gives the
translation of length \(8r\). Its fundamental axis segment projects
to a closed walk. Consecutive translates concatenate geodesically
and the star maps are bijective, so the walk is cyclically reduced.
Any premature vertex repetition would give a shorter cycle by taking
a shortest interval between repeated vertices. Proposition~\ref{prop:lower} bounds
every cycle below by \(4(2r)=8r\). Thus the segment itself projects
to a simple cycle of length \(8r\).

At each \(A_i\) the trace correction \(x\) is a unit. Both auxiliary radical
depths are zero, so these elements lie outside \(\Gamma_{2r,1,1}\).
Membership there would require \(A_1A_2\mid x\) as well.
\end{proof}

\begin{corollary}\label{cor:frobsharp}
In the same tower, for every \(j\ge0\) and every \(r>0\) such that
\[
            r\equiv p^j r_0 \pmod {m_q},
\]
one has \(\girth(X_{2r})=8r\).
\end{corollary}
\begin{proof}
At \(p^j r_0\) take scalar \(\lambda^{p^j}\). Raising the initial
correction to the \(p^j\)-th power preserves the residue tests
by Frobenius, including the value \(-4\) in odd characteristic.
The moving test persists as well. Apply \eqref{eq:shortperiod},
Lemma~\ref{lem:monomial} and Proposition~\ref{prop:lower}.
\end{proof}

\section{Comparing the levels}\label{sec:compatibility}

The order at a split division place, the stabilizer at an unmarked
place and the two lattices at infinity play different roles.
We record exactly what varies in the construction.

\begin{lemma}\label{lem:fixed}
Take \(s\) and, in characteristic two, \(c_1,c_2\) as in
Section~\ref{sec:data}. Choose \(\lambda\) as in
Theorem~\ref{th:progressions} and any two of the successful sextic
orbits there. The resulting tower has the original full compact
conditions, including the full stabilizer at zero and a fixed
type-one lattice with its dual at infinity. For every exponent in
Corollary~\ref{cor:frobsharp} a witness \(\gamma\) has
\[
  \Nrd_{D/E}(\gamma-1)=\lambda_j^2 s^{2r},\qquad
  \ell_{\TT}(\gamma)=8r,\qquad
  N_{2r}=N_1q^{15r-6-\one_{2\nmid r}},
  \quad \lambda_j=\lambda^{p^j}.
\]
Here \(\ell_{\TT}\) denotes minimum displacement in edges.
\end{lemma}
\begin{proof}
The first two tests on each orbit imply precisely the two local
degree conditions of Section~\ref{sec:data} and Lemma~\ref{lem:fit}.
The additional test concerns the polynomial \(P_x\) only.
Fix the marked mates and the remaining orientations as in
Lemma~\ref{lem:density}. Fix all coherence choices of orders, the
lattice of \(o\) and its dual. The transporters in Lemma~\ref{lem:fit}
conjugate the embedding into these conditions. They preserve each
division filtration and leave the graph groups in \eqref{eq:Gamma}
unchanged. At infinity their effect on the embedded planes is an
isometry. No basis for the varying axis has to fix \(o\).
Lemma~\ref{lem:root} then changes only the element within the fixed
subgroup. No conjugator there is required to lie in a graph group.

For \(x=\lambda_j S^r\) the two conjugates of \(u\) over \(F\)
have product \(-1\) or \(1\). Thus
\(\Nm_{E'/E}S=s^2\) with the specified scalar in the pullback.
The centralizer formula gives \(\Nm_{E'/E}(-x)\) as claimed.
The sole pole has order \(4r\) over the constants of \(E\).
With \(\deg_u x=4r\) this saturates the determinant inequality
exactly at length \(8r\). Substitution in \eqref{eq:size} gives the
two values of the exponent for the two parities of \(r\).
\end{proof}

\begin{lemma}\label{lem:powers}
The witness constructed in the proof of Lemma~\ref{lem:fixed}
with \(x=\lambda_j S^r\) has infinite order and is
primitive in \(\Gamma_{2r,0,0}\), meaning that it has no proper
root there. Primitivity here refers to the indicated level. At the two auxiliaries put
\(v_i=x\bmod A_i\) and take a root \(z_i\) of
\(Z^2-(2+v_i)Z+1\) in \(\F_{q^{24}}\). The order of its deck
transformation in \(Y_{2r}\to X_{2r}\) is
\[
 e=\operatorname{lcm}(\operatorname{ord}z_1,\operatorname{ord}z_2),
 \qquad 17\le e,\qquad e\mid q^{12}+1.
\]
This order is constant on the progressions of
Corollary~\ref{cor:frobsharp} with the specified scalars.
The exact cycle first closes upstairs after \(e\) traversals.
\end{lemma}
\begin{proof}
Translation by a positive distance has infinite order. A nontrivial
root in the same graph group would act freely and without inversions
on the tree. It would preserve the axis of its power and act there
by a shorter translation, contradicting Proposition~\ref{prop:lower}
by projection. This is a second way to rule out a shorter period
along the axis. The argument by repeated vertices also rules out
self-intersections with no period. In fact the simple cycle gives
a member of a free basis up to conjugacy. Extend the cycle with
one edge deleted to a spanning tree and use the omitted edge
as a generator.

For \(a\) of exact positive depth \(t\) at \(s\), write
\(n=p^b n'\) with \(p\nmid n'\). Then
\[
 v_D(a^n-1)=p^b t .
\]
Indeed the second factor in \(a^{n'}-1=(a-1)\sum_{i=0}^{n'-1}a^i\)
reduces to a unit, and taking a \(p^b\)-th power multiplies the
valuation by \(p^b\). Translation lengths multiply by \(n\)
for positive powers. In particular the \(p^b\)-th power of an
initial witness is an exact witness at \(r=p^b r_0\).
Its trace correction is \(x^{p^b}\) by the two eigenvalues.
Its root has too little depth to close up at this new level.

At an auxiliary the reduction of the centralizer division order
has residue field \(\F_{q^{24}}\) over \(\F_{q^{12}}\). Its inclusion
into the degree-four division order induces an isomorphism on
residue fields by the doubled valuation and equal cardinalities.
The reduced element solves the displayed equation. If the residue
polynomial is irreducible its two roots are inverse under the
\(q^{12}\)-power map. The only remaining case is the double root
\(-1\) in odd characteristic. In either case neither root is one
since \(v_i\ne0\), and the two orders agree. The deck group in
Proposition~\ref{prop:indices} therefore gives the stated \(e\).
A change of \(r\) by the period preserves the residues, and Frobenius
preserves root orders. In fact for the chosen progressions both
auxiliaries have irreducible reduction from the outset, so each
order exceeds two. Since \(4\nmid q^{12}+1\), each has an odd
prime divisor \(l\). The order of \(q\bmod l\) divides 24 but
does not divide 12. It is therefore 8 or 24, so \(l\equiv1\bmod8\)
and \(l\ge17\). Each traversal acts on the fibre by the
corresponding deck element up to inversion. The first closed lift
is simple, since different positions on the original simple cycle
have distinct projections and each fibre orbit has size \(e\).
In particular \(\girth(Y_{2r})\ge8r+24\) by the independent determinant bound. The length \(8re\) exceeds even the upper bound \(8r+54\)
of Corollary~\ref{cor:both}.
\end{proof}

\begin{lemma}\label{lem:alllevels}
Let \(\mathbf h=(h_s,h_{\ma},h_{\mb})\ne0\) have nonnegative
integer entries. Put \(D_{\mathbf h}=\sum_v(\deg v)h_v\), summing
over the three marks. The graph \(Z_{\mathbf h}\) is finite,
connected, simple, bipartite and \(d\)-regular, with
\[
 2D_{\mathbf h}\le\girth(Z_{\mathbf h})\le 2D_{\mathbf h}+86 .
\]
For \(\mathbf h^+=(\max(h_v,1))_v\) the projection
\(Z_{\mathbf h^+}\to Z_{\mathbf h}\) is a regular cover.
If the spectral bound holds at all strictly positive triples,
it holds at every such \(\mathbf h\).
\end{lemma}
\begin{proof}
Any positive mark kills stabilizers as in Proposition~\ref{prop:lower}.
The degrees of the two mates over the quadratic constants sum to
the base degree. Thus the same proof gives the lower bound, which
is at least four. For the upper bound take the least positive odd
\(j_v\ge h_v/2\) and set
\(x=uS^{j_s}A_1^{j_{\ma}}A_2^{j_{\mb}}\).
The four valuations in \eqref{eq:fourfields} are odd, giving a
nonsquare discriminant for odd \(q\) and an odd pole of \(1/x\)
for even \(q\). Lemma~\ref{lem:root} applies and
\(2\deg x=2+4\sum_v(\deg v)j_v\le 2D_{\mathbf h}+86\)
since \(2j_v-h_v\le3\). The covering argument of
Proposition~\ref{prop:indices} applies at all formerly zero depths.
Pullback divided by the square root of the number of sheets is an
isometric adjacency intertwiner as in \eqref{eq:pull}.
\end{proof}

The sharper uniform bounds of Theorem~\ref{th:main} follow from
Corollary~\ref{cor:both} and Proposition~\ref{prop:target} in
Appendix~\ref{app:bounds}. None of the preceding cycle arguments
requires a spectral hypothesis.

\section{From one shore to a cuspidal summand}\label{sec:occur}

For a compact open \(C'\subset G(\A_F)\) let \(V_{C'}\) be the space
of complex functions on \(G(F)\backslash G(\A_F)/C'\) with the
quotient inner product. Write \(R(g)f(x)=f(xg)\) on the ambient
automorphic space and use the corresponding integrated action for
Hecke functions. We begin with the cover level
\[
                      K=K_f(h,1,1)P .
\]
A rational unitary element identifying two points with finite
coordinate one at this level has reduced norm a unit at every finite
place, and at infinity as well by conjugate norm one. It is therefore
a constant in \(E\). Its reduction at \(s\) is one, so the element
lies in \(H(F)\). Thus the finite identity component with right
compact \(P\) identifies with the type-one vertices of \(Y_h\),
via \([1,g_\infty]\mapsto[\mskip1mu g_\infty o\mskip1mu]\).
The edge and vertex transitivity of Lemma~\ref{lem:tree} applies also
to the other shore and to edges. Denote by \(i\) extension of
a type-one function by zero to \(V_K\).

Choose a Witt pair \(e,f\) adapted to \(o\) and let \(a_\pi\) scale
it by \(\pi,\pi^{-1}\), acting trivially on the complementary plane.
By \eqref{eq:axis} and sphere transitivity,
\begin{equation}\label{eq:two}
 D_2=\one_{Pa_\pi P}/\vol(P),\qquad
 R(D_2)i=i\bigl(A_{Y_h}^2-dI\bigr)\big|_{\text{type one}} .
\end{equation}
Indeed the infinite-place action preserves the component. The double
coset counts all projected two-step paths with multiplicity after
removing the \(d\) immediate returns.
In shore coordinates write \(A_{Y_h}=\left(\begin{smallmatrix}
0&B\\B^*&0\end{smallmatrix}\right)\). For \(a>0\), the solution space
of \(BB^*x=a^2x\) maps bijectively to either eigenspace of sign
\(\pm a\) by \(x\mapsto(x,\pm B^*x/a)\). The two signs thus use
the same type-one equation, counted once. The shores are
equinumerous by regularity, so \(\ker B^*\) and \(\ker B\) have
equal dimension. If zero occurs, choose a nonzero vector of
\(\ker B^*\) for the type-one solution.

There is also a direct positivity check. Let \(P'\) be the adjacent
vertex fixer. On \(P\)-fixed vectors the normalized compact averages
satisfy
\[
 e_P e_{P'}e_P=(R(D_2)+dI)/d^2 .
\]
Each average chooses uniformly among \(d\) neighbors. Of the \(d^2\)
paths, \(d\) return and the others reach each distance-two vertex
once. Thus \(R(D_2)+dI\) is positive on the entire space.

\subsection{The level used for excursions}
Let \(m=\lceil h/4\rceil\) and use the divisor
\(N=ms+\ma+\mb\) on \(\mathbf P^1_{\F_q}\). For the model in
Section~\ref{sec:model}, denote the kernel of reduction at \(N\)
by \(\jet\). The equality
\(\pi_v\OO_{D_w}=\PP_w^4\) gives depths \((4m,4,4)\).
The multiplicity at infinity is zero, so \(P\) is unchanged
\cite[\S\S4.10, 4.13, 5.1, 5.3]{LH}. The three finite levels can be compared on \(G\) before
intersecting with \(H\).
\begin{center}
\begin{tabular}{@{}lccc@{}}
\toprule
Finite compact & \(s\) & \(\ma\) & \(\mb\)\\
\midrule
\(K_f(h,0,0)\) for \(X_h\) & \(U_h\) & \(U_0\) & \(U_0\)\\
\(K_f(h,1,1)\) for \(Y_h\) & \(U_h\) & \(U_1\) & \(U_1\)\\
Finite part of \(\jet\) & \(U_{4m}\) & \(U_4\) & \(U_4\)\\
\bottomrule
\end{tabular}
\end{center}
All other finite compacts agree. The subgroup \(\jet\) is normal in
\(K\) and satisfies
\begin{equation}\label{eq:average}
 [K:\jet]=q^{8(4m-h)+144},\qquad
 V_K=e_K V_{\jet},\qquad
 e_K=\frac1{[K:\jet]}\sum_{g\in K/\jet}R(g).
\end{equation}
The full positive layers have sizes \(q^8,q^{24},q^{24}\).
The exponent is \(168,144,168\) at \(h=1,4,5\), respectively.
We pull back the \emph{entire} quotient. The special-unitary
index \eqref{eq:index} measures a different fibre.

Fix any \(n\ge1\). Write \(P_n\) for the model kernel of length
\(n\) at infinity and \(J=K(N+n\infty)=K(N)_f P_n\).
Pullback from \(V_K\) to \(V_J\) is injective. We have
\([K:J]=q^{8(4m-h)+144}[P:P_n]\). Averaging back factors as \eqref{eq:average} and the normalized average over \(P/P_n\).
At level \(J\) use \(D_2\) tensored with the normalized finite
\(K_f(h,1,1)\)-unit, denoting its action by \(R(D_2)\) as before.
Both \(e_K\) and this operator belong to the full Hecke action at \(J\).

For any adjacency eigenvalue \(\lambda\), choose a nonzero
type-one solution \(x\) as above. The pullback \(v\)
of \(ix\) satisfies
\begin{equation}\label{eq:out}
     0\ne v\in V_J,\qquad e_K v=v,\qquad R(D_2)v=t_\lambda v,
             \qquad t_\lambda=\lambda^2-d .
\end{equation}
One cannot insist on keeping this support in a simple module.
A central idèle at \(\ma\) lifting a generator of
\(\F_{q^6}^{\times}\) on one mate, with inverse mate and one elsewhere,
moves the component off itself. A rational identifier would have
constant norm one by \(s\), impossible since the fourth power of
the generator is nontrivial. This central translation acts by a
scalar on any simple level Hecke module in \(V_J\).

\begin{lemma}\label{lem:change}
The component identification, shore equation \eqref{eq:two} and
transport to \eqref{eq:out} hold with \(Y_h\) replaced by
\(Z_{\mathbf h}\) for any strictly positive triple and
\(K=K_f(\mathbf h)P\). The model divisor and averaging index are
\[
 N=\sum_v \lceil h_v/4\rceil v,\qquad
 [K:K(N)]=q^{4\sum_v(\deg v)(4\lceil h_v/4\rceil-h_v)} ,
\]
where \(v\) runs over the three marks.
\end{lemma}
\begin{proof}
The constant determinant is still one by positive depth at \(s\).
The same central translation at \(\ma\) moves the component by
positive depth there. Only the finite invariance changes. The
model kernel has radical depth \(4\lceil h_v/4\rceil\) at \(v\),
with intervening layers of size \(Q_v^4\) on \(G\), by the
calculation before \eqref{eq:index}. This gives the index. The
vertex fixer, its double coset and the positive jet at infinity
are unchanged.
\end{proof}

Henceforth the argument at \(K\) applies to every strictly positive
triple. We use the same notation \(J\) for the finer divisor level.

\subsection{Keeping a larger compact}\label{sec:larger}
Let \(\mathbf t\ne0\) be any nonnegative triple. Work at
\(\mathbf h=\mathbf t^+\) of Lemma~\ref{lem:alllevels} and write
\(K^\circ=K_f(\mathbf t)P\), \(K=K_f(\mathbf h)P\).
The component identification at \(K^\circ\) still holds.
The rational reduced norm is constant and one positive mark forces this
constant to be one. Start with the type-one solution downstairs.
Extend it by zero to the \emph{whole} adelic space \(V_{K^\circ}\),
then pull back to \(V_K\) and \(V_J\). This order matters.
The restriction over the finite identity representative is the
graph pullback, and the full preimage may contain other components.
The double coset at infinity does not change the finite representative.
It follows that the pulled-back vector satisfies \eqref{eq:out} and
also
\begin{equation}\label{eq:keep}
                        e_{K^\circ}v=v .
\end{equation}
The normalized average belongs to the full level algebra since
\(J\subset K^\circ\). For \(\mathbf t=(h,0,0)\) its additional
finite index over \(K\) is \((q^{24}-1)^2\), since both full
residue unit groups occur. The graph covering degree \(c_6^2\)
uses their norm kernels. Extending a function on just the
identity component upstairs by zero need not impose
\eqref{eq:keep}. We carry this equation through every Hecke map below.

\subsection{The ordinary adelic space}
\begin{lemma}\label{lem:torsor}
The kernel of \(H^1(F,G)\to\prod_v H^1(F_v,G)\) is trivial.
\end{lemma}
\begin{proof}
Reduced norm maps a locally trivial torsor to a locally trivial
class for the norm-one torus, represented by an element of
\(F^\times/\Nm_{E/F}E^\times\). Every odd-degree finite prime has
even exponent in a representative because it is inert unramified.
Each even-degree prime is the product of conjugate monic polynomials,
and constants are norms. Factorization in \(\F_q(T)\) kills this
class. The kernel of reduced norm is the simply connected semisimple
group \(H\) of type \(A_3\), so exactness and Harder's Satz A
\cite{Harder} give the result.
\end{proof}

A division place excludes proper rational parabolics, so all forms
are cuspidal. Opposite split valuations of a central idèle can be
cancelled by ratios of conjugate monic polynomials. The center
modulo rational points is therefore compact, and the trivial central
lattice is discrete, torsion-free and cocompact.
Lemma~\ref{lem:torsor} leaves just the ordinary adelic space in
\cite[Remark 12.2]{VL}, with \emph{all} its finite components.
The curve is smooth, proper and geometrically connected and we use
the connected parahoric model of Section~\ref{sec:model}.
Infinity remains a nonreductive site even at multiplicity zero.

Take coefficients in a sufficiently large finite extension of \(\Q_\ell\), \(\ell\ne p\),
containing \(\sqrt q\) as in \cite[p.~157]{VL}, then extend to \(\overline{\Q}_\ell\)
and identify this field with \(\C\) taking \(\sqrt q\) to the positive
root. All continuity assertions concern the \(\ell\)-adic topology.
In particular all finite averages are defined, also for \(p=2\).

\subsection{One embedded copy}
\begin{proposition}\label{prop:occurrence}
If \eqref{eq:out} is soluble there is a solution \(y\) in one
embedded irreducible cuspidal representation \(\Pi\) in a single
generalized excursion space. It retains \eqref{eq:keep} when
imposed. At any prescribed lift where the original solution is
nonzero, one can choose \(y\) nonzero there. The same parameter
gives the good split values and the asserted local comparisons
on this copy.
\end{proposition}
\begin{proof}
Use the generalized decomposition of
\cite[Theorem 12.3, Remark 12.4]{VL} at the divisor level.
Each block is stable under the full Hecke algebra
\(\mathcal H_J\), with compatible blocks under refinement.
This includes the operators at the divisor itself. Projection along the other blocks is Hecke equivariant,
even if the projection is not orthogonal. Within each block
decompose the Hecke module into simple modules, using closure
under adjoints for the quotient inner product. Every resulting
component of \(v\) satisfies all the homogeneous Hecke equations
of \(v\). At the prescribed lift their sum is nonzero, so at least
one component \(y\) is nonzero there. Call its simple module \(S\)
and the block character \(\chi\).

For the graph vector choose the lift over a point of the original
shore where \(x\ne0\). Then \(y\) descends by \eqref{eq:keep}
(or \eqref{eq:out} if \(K^\circ=K\)) and restricts there to a
nonzero solution for \(A^2-dI\) with eigenvalue \(t_\lambda\).
It need not recover \(x\) or retain its support.

The generalized eigenspace suffices. An excursion need not act
as a scalar on this particular embedding.
Let \(\Pi\) be the smooth adelic span of \(S\). Averaging translates
back gives Hecke operations, so \(\Pi^J=S\). A submodule with zero
\(J\)-invariants is orthogonal to all translates of \(S\), by inverse
translation and averaging, hence zero. Any other contains \(S\).
The Hilbert closure splits off and adds no smooth vectors since
each compact level is finite dimensional. For any \(g\) take a
divisor kernel \(J'\subset J\cap gJg^{-1}\). On \(S\),
\(e_{J'}R(g)e_{J'}=R(g)\). Full Hecke stability at this finer level
therefore puts every translate of this very copy in the same
generalized block in the limit. Different embeddings of an abstract
representation may have different blocks.

To identify the local factor, normalize \(y\) to norm one.
As \(y\) is \(K\)-fixed the finite idempotent fixes it.
The \(P\)-spherical algebra is generated by \(D_2\), since its
\(j\)-th power has leading coefficient one at distance \(2j\)
by uniqueness of geodesics and Lemma~\ref{lem:tree}.
Thus \(e_P R(g_\infty)e_P y\) is scalar times \(y\).
Inserting \(e_P\) against a finite translate shows that the matrix
coefficient at \(y\) factors over finite places taken together and
infinity. Hence
\(R_f(a)y\otimes R_\infty(g)y\mapsto R_f(a)R_\infty(g)y\)
preserves Gram matrices and identifies the tensor product of the two
spans with \(\Pi\). Both spans are irreducible by irreducibility of \(\Pi\). The infinity span is admissible since its vectors retain the finite
\(K_f(\mathbf h)\)-invariance. It has the required \(P\)-fixed vector.

\paragraph{Comparison on an embedded summand.}
Li-Huerta \cite[Theorem A, pp.~2 and 49, \S6.16]{LH}
defines the relevant cuspidal representations to be irreducible
summands in a single generalized eigenspace for the global Weil
excursion algebra. On such a summand the local Fargues--Scholze
parameter is the semisimplified restriction of its global
parameter. This holds at every place. The degree-one and split
simplifications in the introductory sketch are absent from the
theorem. For the local group at a closed point of degree \(a\),
use the embedding of Weil groups and the residue size \(q^a\)
of \cite[\S\S5.1, 5.10--5.12, 5.17]{LH}.
Here the based action on the dual \(\GL_4\) factors through \(E/F\)
globally, through \(k'/k\) at infinity and trivially at a split mark. Inner twisting leaves this
action unchanged \cite[\S5.7]{LH}.

\paragraph{The generalized character on Weil tuples.}
The excursion on a Weil tuple in \cite[\S\S6.6, 6.9--6.11]{LH}
uses the same creation and annihilation maps as
\cite[(9.3), \S12.3.4]{VL}. The middle action is obtained from
partial Frobenius and geometric monodromy. More precisely the
surjection of the partial Frobenius group onto the product of
Weil groups in \cite[Remark 8.18, (8.3), Proposition 8.27]{VL}
is the one in \cite[\S\S1.2.6--8, (1.9)]{Xue}.
Both actions pull back to the same action of a lift
with component degrees \(n_i\), using the corresponding partial
Frobenius powers and specialization. The nonsplit specialization
isomorphisms are given in \cite[\S6, Theorem 6.0.12]{Xue}.
On the Hecke-finite part this identifies the Weil action with
the restricted Galois action. Thus \(\chi\) restricts to the
character on those tuples. The global Weil group contains the
geometric group and maps onto the integral Frobenius powers.
It is dense and restriction preserves the Zariski closure by
continuity. Consequently the comparison concerns this very
parameter. Equivalently, at a positive jet the equality of
operators in \cite[Theorem 6.13]{LH} makes the local central
scalar on a nonzero invariant vector equal to its generalized
global eigenvalue. A power of their difference kills the vector.
At a good split place the spherical operators act on the simple
level space through the Satake character of this parameter
\cite[Theorem 12.3]{VL}. Indeed their compact-level actions are
central in the full level Hecke algebra there. The generalized
values on the excursion block are therefore actual scalars on \(S\).
In particular all the split equations used below occur together on
the transported vector \(y\in V_K\).
\end{proof}

Write \(\ggE=\Gal(\bar F/E)\) and \(R_\Pi\) for the continuous
standard coordinate on \(\ggE\) of the parameter just obtained.
On \(W_{k'}\) the characteristic polynomial is unchanged by
semisimplification. Its coefficients are conjugation invariants
on the identity component of \(\GL_4\rtimes\Gal(E/F)\), extended
by zero on the other component. Here invariance is under \(\GL_4\).

\section{The local consequence of an outlying eigenvalue}\label{sec:infty}

Use geometric Frobenius for a uniformizer under local reciprocity.
Fix a geometric Frobenius lift \(\tau\) at \(k\) and put \(\phi=\tau^2\) at \(k'\).
For a four-dimensional representation \(V\) of \(\ggE\) let \(a(V)\)
denote the multiset of base-\(q\) logarithms of the complex absolute
values of the eigenvalues of \(V(\phi)\).

\paragraph{The constant line.}
The constant functions are cuspidal here. They belong to one
generalized block. In fact for any smooth unitary automorphic
character \(\Omega\) at a level fixing it, its Hecke character
has multiplicity one. A vector with that character satisfies
\(e_JR(g)e_J u=\Omega(g)u\) for all \(g\). Equality of norms in
orthogonal projection gives \(R(g)u=\Omega(g)u\), which determines
the function by its value at the identity. Hence exactly one
block projection is nonzero on the line. This applies to the
constants and at every refinement.

Let \(R_0\) denote the standard coordinate for the constants
on \(\ggE\). Let \(\zeta\) be the constant-field character taking
degree-one geometric Frobenius over \(E\) to \(q\). Its continuous
extension exists since \(q\) is an \(\ell\)-adic unit. Put
\[
 U_{\rm triv}=\zeta^{-3}\oplus\zeta^{-1}\oplus\zeta\oplus\zeta^3 .
\]
At good split places the normalized spherical roots for constants
are \(Q_v^{-3/2},Q_v^{-1/2},Q_v^{1/2},Q_v^{3/2}\) by induction
of constants. In the split minuscule convention of
\cite[Remark 1.21 and p.~158]{VL}, the orbit has dimension
three. The shift sign cancels the Satake sign and the positive
half Tate normalization contributes \(Q_v^{-3/2}\). The dual
minuscule operator uses the same normalization. The ordinary good Satake identity and
Lemma~\ref{lem:density}, which is independent of local comparison,
give \(\tr R_0(g)=\tr U_{\rm triv}(g)\) for all \(g\in\ggE\).
The root list is unchanged by inversion. We use the standard
normalization here, before passing to products of traces.

\paragraph{Tests on the same copy.}
We record the two invariant functions used in the comparison
of Proposition~\ref{prop:occurrence}. We evaluate the first at
\(\phi,\phi^2\) and the second at a split geometric Frobenius.
Write \(\vartheta\) for the pinned involution. For the infinity
test induce the standard representation from \(\GL_4\) to
\(\GL_4\rtimes\langle\vartheta\rangle\), obtaining \(W\).
For either parameter write \((A,\vartheta)\) at \(\tau\).
Then \(D'=A\vartheta(A)\) at \(\phi\) satisfies
\(\vartheta(D')=A^{-1}D'A\). With the identity and trace in
\(W^\vee\boxtimes W\), the test at \((1,\phi^j)\) is
\(2\tr((D')^j)\). Both tensors are invariant under the entire
diagonal group. Division by two is valid in characteristic zero.
For the split mark use instead the conjugation action on
\(\End(\C^4)\), extending by the derivative of the pinned
involution. At any \(g\) in the split Weil subgroup the same tensors
give
\[
                     b_V(g)=\tr V(g)\tr V(g^{-1})
\]
for the standard coordinate \(V\). This construction needs no
equality of the two induced standard traces at a general split element.

\paragraph{Away levels in the center comparison.}
There is a useful detail in applying the indicator argument of
\cite[pp.~47--48]{LH} to these tests. Commutation at one fixed
level alone need not generate all component indicators from
those of finite representative one. Keep the local jet fixed.
Write \(C\)
for its away level, including infinity for a finite site. Express
a vector as a sum of indicators of classes \([a_i,g_i]\) with
\(g_i\) local. Refine away to a divisor kernel
\(C'\subset C\cap\bigcap_i a_i C a_i^{-1}\) deep enough for the
preferred indicators \([1,g_i]\) for this test. Apply
\(e_C R^{\rm away}(a_i^{-1}) e_{C'}\) to each corresponding
preferred indicator. The result is supported over the desired
class since \(C'a_i C=a_i C\). It is positive at its representative
by openness and constant on that class by invariance. It is
therefore a nonzero multiple of the full pullback. The comparison
extends to the vector by commutation of the two actions with
these finer away operators. This use of commutation is separate
from block stability. The local center acts by a scalar on the
irreducible local factor, by the central character of its local Hecke module. On the same vector the global operator has the
unique generalized eigenvalue of the block. Equality forces the
two scalars to coincide. This proves the required transfer from
the indicated center identities, one test at a time.

\begin{proposition}\label{prop:forced}
Put \(C_q=q+q^{-1}\), \(H_q=q^3+q^{-3}\) and
\(x=\lambda^2/\beta-2\). The first infinity test gives
\begin{equation}\label{eq:firstpower}
 \tr R_\Pi(\phi)=x+C_q,\qquad b_{R_\Pi}(\phi)=(x+C_q)^2 .
\end{equation}
With the second test the roots at \(\phi\) are
\(z,z^{-1},q,q^{-1}\), where \(z+z^{-1}=x\). In particular
\(a(R_\Pi)=\{-1,1,-u,u\}\) with \(u=\log_q|z|\) for
\(|z|\ge1\). The value of \(u\) is zero throughout the closed
band, strictly between zero and three for open outliers and
three at the valencies.
\end{proposition}
\begin{proof}
We first determine the spherical character from \(t_\lambda\).
Let \(Q\) stabilize \(k'e\) in the Witt pair used for \(a_\pi\).
Its Levi group is \(k'^\times\times\U_2(k)\), with compact binary
factor. Let \(I_z\) be normalized induction from the unramified
character taking \(\pi\) to \(z\) on the first factor and trivial
on the second. We have \(G(k)=QP\) by transitivity of \(P\) on
isotropic lines, and \(I_z^P\) is a line. On the radical modulo its
center, conjugation by \(a_\pi\) scales the four base coordinates
of the binary plane by \(\pi\), and it scales the trace-zero central
line by \(\pi^2\). Hence \(\delta_Q^{1/2}(a_\pi)=q^{-3}\).

For \(g=bp'\), with \(b\in Q\), \(p'\in P\) and \(be=ae\), the
height change from \(o\) is \(2v(a)\). The two-step sphere has
\(1,\beta-1,\beta^2\) vertices of height change \(-2,0,2\),
respectively, by the unique descending edge. The normalized
section with value one at the identity has values
\(\beta/z,1,z/\beta\) there. Thus the character equation is
\begin{equation}\label{eq:spherical}
 t_\lambda=\beta(z+z^{-1})+\beta-1,\qquad
 \lambda^2=\beta(2+z+z^{-1}).
\end{equation}
As \(z\) increases from \(1\) to \(\beta\), the last expression
increases strictly from \(4\beta\) to \(d^2\).
For \(2\sqrt\beta<|\lambda|\le d\) choose the unique \(1<z\le\beta\).
For \(|\lambda|\le2\sqrt\beta\) take either root on the unit circle,
since \(\lambda^2/\beta-2\in[-2,2]\). Put \(u=\log_q|z|\).

Both reciprocal choices of \(z\) present \(\Pi_\infty\) as a
subquotient. To see this, specialize compact induction of \(\one_P\)
at the character \(D_2\mapsto t_\lambda\). The specialization is
generated by a fixed line, of dimension at most one by averaging
and nonzero by the map to \(I_z\). Every proper submodule has zero
fixed space, as does their sum by averaging. The resulting unique
simple quotient is \(\Pi_\infty\), since its fixed vector gives
a surjection onto this irreducible representation. The nonzero
image in \(I_z\) has the same quotient, even at reducibility.

\paragraph{The outer two coordinates.}
Use \cite[IX.0.5(i),(vi)--(viii), Corollary IX.7.3]{FS}. For the split
Weil subgroup the dual Levi map is
\((r,s',A)\mapsto\diag(r,A,(s')^{-1})\).
Here \(r,s'\) are the two coordinates of the dual of
\(\Res_{k'/k}\mathbf G_m\), and \(A\) is the binary coordinate.
The corollary covers every irreducible subquotient of unnormalized
induction over our equal-characteristic field. Including the
half-modulus gives \(r=s'=zq^{-3}\) at \(\phi\). Indeed \(\tau\)
interchanges the torus factors of the Weil restriction, so
\(\tau^2\) evaluates the character at one extension uniformizer
in each coordinate. The correction in \cite[p.~334]{FS} uses the
cocharacter \(2\rho_G-2\rho_{\mathrm{Levi}}=(3,0,0,-3)\)
on \((\sqrt q)^2\) at this element of base degree two.
The outside coordinates are therefore \(z,z^{-1}\).
One can check this normalization independently using the two reciprocal
presentations. A common shift \(c\) would give outer pairs
\(\{cz,(cz)^{-1}\}\) and \(\{c/z,z/c\}\). Cancelling the same
binary polynomial forces \((c-c^{-1})(z-z^{-1})=0\). Test this at the trivial
spherical representation, for which \(z=\beta\) gives unnormalized
induction of constants. Thus \(c^2=1\), enough for the moduli at every
\(z\), since the correction is independent of the character.
Direct substitution of \(z=\pm1\) in this last identity alone
would give no information.

\paragraph{Determining the binary factor from the constants.}
The middle coordinate at \(\phi\) is the same for all \(z\).
Indeed the inducing representation on the binary group is
trivial and the middle induction weights vanish. Its pinned
action at \(\tau\) is \(A\mapsto A/\det A\) in dimension two.
The square therefore gives \(A^2/\det A\), of determinant one.
For the constants take \(z=\beta\). The standard trace computed
above is \(H_q+C_q\). The outer two coordinates contribute
\(H_q\), so the binary trace is \(C_q\). Together with the
determinant this gives the actual pair \(q,q^{-1}\). This
calibration avoids the separate quaternion comparison by
\cite[Theorem D]{LH} and \cite[Theorem 5.1]{Bad}.

For the first test we now have the asserted trace. Moreover
\(D'\) and \(\vartheta(D')\) are conjugate, and the latter has
the inverse eigenvalues. Thus \(\tr(D'^{-1})=\tr D'\) and
\(\det D'=1\) by the square formula. With the second test
write \(p_j=\tr((D')^j)\). The characteristic polynomial is
\[
       X^4-p_1X^3+\tfrac12(p_1^2-p_2)X^2-p_1X+1 .
\]
Consequently two traces recover the entire polynomial even at
repeated roots. This proves the assertions.
\end{proof}

\section{A signed trace identity}\label{sec:trace}

We compare the entire space \(V_K\) with a linear quotient.
Here \(K\) can be \(K_f(\mathbf h)P\) for \emph{any} nonzero
nonnegative depth triple. We shall apply the identity at
\(\mathbf h=\mathbf t^+\), and it also holds directly at
\(\mathbf t\), including \((h,0,0)\).
Let \(L=\Res_{E/F}D^\times\) and \(\theta(x)=(x^*)^{-1}\), so
\(G=L^\theta\). At split places use inverse adjoint to identify the
second group factor with the first. In these coordinates \(\theta\)
swaps factors and \(G\) is diagonal. Put \(\KK_v=K_v\times K_v\)
there, where \(K_v\) is the local factor of \(K\). Elsewhere take
the full linear lattice stabilizer, and at infinity the simultaneous stabilizer
of the lattice and its dual. Then \(\KK=\prod_v\KK_v\) is
\(\theta\)-stable and \(\KK\cap G(\A_F)=K\). Normalize the respective
compact groups to volume one, using the product measure on split
pairs and counting measure on the discrete groups. Conjugation has
determinant one on each Lie algebra as seen after splitting. Thus
the groups are unimodular. Use right translation throughout.

Call a split place good if it is unmarked and the model there is
hyperspecial. Use the first mates
chosen once as in Lemma~\ref{lem:density}. At finitely many of
them allow compactly supported bi-\(K_v\) functions \(f_v\) on
determinant valuation zero. Lift each to \(f_v\otimes\one_{K_v}\).
At every other place take the respective compact units of the two
Hecke algebras. Extend this rule linearly to \(f\mapsto\ff\).
It preserves convolution and adjoints. The tests include polynomials
in the self-adjoint elements
\begin{equation}\label{eq:tests}
 h_v=Q_v^{-3}T_v*T_v^*,\qquad
 T_v=\one_{K_v\diag(\pi_v,1,1,1)K_v}.
\end{equation}
The two opposite determinant valuations cancel in \eqref{eq:tests}.

We allow signed tests because the separation argument in
Section~\ref{sec:band} uses a polynomial in several \(h_v\).
Even a positive operator can have an integral kernel taking both signs.

Let \(j_\infty\) be the scalar idèle equal to \(\pi\) at infinity and
one elsewhere. Use the periodic space and its full level
\[
 \mathcal H=L^2\big(L(F)\langle j_\infty\rangle\backslash L(\A_F)\big),
 \qquad \VV=\mathcal H^{\KK}.
\]
Here \(\Theta u(y)=u(\theta y)\) is complex linear and
\(\theta(j_\infty)=j_\infty^{-1}\).
Both compact levels are finite by the compactness proof of
Section~\ref{sec:tree}, now using \(j_\infty\) to reduce the degree.

Write \(\RR\) for right translation on the ambient
space and its integrated action at level \(\KK\). Put
\[
 \partial(y)=\deg_E\Nrd y,\quad \omega(y)=\mathrm i^{\partial(y)},\quad
 M_l u=\omega^l u,\quad \eps_0=\tfrac14\sum_{l=0}^3 M_l .
\]
Degrees are over \(\F_{q^2}\). Rational and compact elements have
degree zero. The scalar period has idèle degree one and
\(\partial(j_\infty)=4\). Thus \(M_l\) is well defined for
\(l\bmod 4\) and \(\eps_0\) multiplies by the indicator of
\(\partial\equiv0\bmod4\). Since \(\partial(\theta y)=-\partial(y)\)
and every lifted test has degree-zero support,
\[
 \Theta M_l\Theta=M_{-l},\qquad M_l\RR(\ff)=\RR(\ff)M_l .
\]
In particular \(\eps_0\) commutes with both \(\Theta\) and \(\RR(\ff)\). More generally
\(\RR(g)M_l=\omega(g)^lM_l\RR(g)\), so the individual multipliers
can move an occurrence.

\begin{proposition}\label{prop:trace}
For every test above, including arbitrary complex linear combinations,
\begin{equation}\label{eq:trace}
        \tr_{V_K}R(f)=\tr_{\VV}\bigl(\eps_0\RR(\ff)\Theta\bigr).
\end{equation}
\end{proposition}

\begin{proof}
Evaluate the diagonal coefficients on double-class indicator functions at
their representatives. In the twisted integral the condition on
the integration variable \(v\) is
\(yv\in L(F)\langle j_\infty\rangle\theta(y)\KK\).
The argument \(y^{-1}\delta j_\infty^n\theta(y)\) has degree
\(4n-2\partial(y)\). Choose representatives of degrees \(0,1,2,3\).
Only \((\partial(y),n)=(0,0),(2,1)\) can meet the support.
Denote the corresponding unweighted sums by \(A_0(f),A_2(f)\).
Then
\[
 \tr_{\VV}(M_l\RR(\ff)\Theta)=A_0(f)+(-1)^l A_2(f).
\]
The weights of \(A_2(f)\) are \(1,-1,1,-1\).
The mean of the four traces is exactly \(A_0(f)\). Its representatives
have exact degree zero, so no nontrivial period identifies two of them.
Conversely, with \(n=0\) the support forces exact degree zero.

The unit test detects the second term. Use a Witt pair followed by
\(\langle1,\pi\rangle\) and take \(y=1\) off infinity, with
\[
 B_\infty=\begin{pmatrix}0&1\\1&0\end{pmatrix}\oplus\diag(1,\pi),
 \qquad
 y_\infty=\diag(\pi,1)\oplus\begin{pmatrix}0&\pi\\1&0\end{pmatrix}.
\]
Then \(y_\infty B_\infty^{-1}\bar y_\infty^t=\pi B_\infty^{-1}\).
Thus \(y^{-1}j_\infty\theta(y)=1\) contributes to the unprojected
unit trace with \((\partial(y),n)=(2,1)\), so \(A_2(\one_K)>0\).
Using the prime-field degree \(2\nu\partial\) in the fourth roots
of unity would give this class weight \(+1\) in all four terms.

Stabilizers of the adelic classes on both sides are trivial.
A stabilizing period is first eliminated by degree. The remaining
rational stabilizers are finite by discreteness and compactness,
and inject into a conjugate of the division group of positive depth at any one positive mark.
For \(L\) it suffices to project to one mate. This is a pro-\(p\)
condition. Every such finite-order element \(u\) has \(p\)-power
order, so \((u-1)^{p^m}=0\) for some \(m\). Division forces \(u=1\).
Consequently each allowed rational element gives one compact coset
in the integral, of volume one. The two traces sum the actual test
values over rational orbits of ordinary and twisted pairs, respectively,
\begin{align*}
 &(\gamma,xK),\quad \gamma\in G(F),\quad
     x\in G(\A_F),\quad f(x^{-1}\gamma x)\ne0,\\
 &(\delta,y\KK),\quad \delta\in L(F),\quad
     y\in L(\A_F),\quad z=y^{-1}\delta\theta(y),\quad\ff(z)\ne0 .
\end{align*}
The actions change \(x,y\) by left multiplication by \(u^{-1}\)
and change the rational elements by
\(u^{-1}\gamma u\) or \(u^{-1}\delta\theta(u)\), respectively.
There are no residual period or stabilizer factors. We first
match pure tensors. The result for linear combinations follows
by linearity.

\paragraph{Integral multipliers.}
For an ordinary pair put \(g=\gamma\) and \(\#=*\). For a twisted
pair put
\[
 g=\delta\theta(\delta),\qquad \#=\Int(\delta)\circ *,\qquad
 \#^2=\Int(g),\qquad g^\#=g^{-1},\qquad y^{-1}gy=z\theta(z).
\]
Since \(D\) is division, \(W=E[g]\) is a field, possibly inseparable
over \(E\). On it \(\#\) is an involution inducing bar on \(E\).
With \(W_0=W^\#\), we have \(W=W_0E\), a separable constant quadratic
extension of \(W_0\). The degree \([W_0:F]=[W:E]\) divides \(16\)
by the action on \(D\). The constant degree of \(W_0\) divides
this number and is odd since \(W_0\) cannot contain \(\F_{q^2}\).
The full constants are therefore \(\F_q\) and \(\F_{q^2}\).

We use two facts about a commutative order \(\mathcal B\) over
unramified quadratic integers, stable under an involution inducing
bar. Write \(I\) for its Jacobson radical. It contains
\(\pi_v\mathcal B\) and is nilpotent modulo this ideal, so
\(\mathcal B\) is \(I\)-adically complete. The residue algebra is a
product of finite fields. A fixed factor carries a nontrivial
involution since it contains the quadratic residue field.
\begin{enumerate}
\item If \(g^\#=g^{-1}\) in \(\mathcal B^\times\), choose \(r\)
so that \(b=r+gr^\#\) is a unit. On exchanged factors use the residues
\((1,0)\). On a fixed factor the map cannot vanish identically, as
one sees by testing \(1\) and a nonfixed element. Lift by the Chinese
remainder theorem. Then \(b/b^\#=g\).
\item Each self-adjoint unit \(C'\) equals \(kk^\#\) for a unit \(k\).
Solve on the residue product by finite-field norms or exchange.
If \(C'/(kk^\#)=1+w\) with \(w\in I^n\), multiply \(k\) by \(1+rw\),
where \(r\in\OO_{E_v}\) satisfies \(r+\bar r=1\).
Lift an element of residue trace one and divide by its unit trace.
This works also in characteristic two.
The error is now in \(I^{2n}\). Iteration proves the assertion in
all characteristics.
\end{enumerate}

Make the following choices once for each minimal polynomial in the
abstract field with generator \(Z\) and \(Z^\#=Z^{-1}\). This
ensures that evaluation commutes with conjugation. At nonsplit places
apply the first calculation to \(\OO_{E_v}[Z,Z^{-1}]\). This is
a finite order since support puts \(g,g^{-1}\), up to simultaneous
conjugation, in the lattice or chain order. At split places use
\(b=e_1Z+e_2\) with the two central idempotents in the chosen order.
This sum is in the algebra.
The coordinates for \(\theta\) use a multiplicative
identification only, so we form the sum before passing to them.
Its multiplicative group coordinates are \((g_1,1)\). Together these choices define
an idèle \(b\) of \(W\) with \(b/b^\#=Z\),
since \(Z\) is a unit almost everywhere.

These evaluations are adelic. In a fixed basis the embedded
integral closure is contained in the ambient order after finitely
many denominators have been cleared, and the same applies to
integral inverses. Tensoring the field injection with a completion
preserves injectivity, so integrality can also be read from the
conjugate chain order.

The idèle \(b\) has degree zero. At nonsplit places it is a unit.
At split places the reduced norm of \(g\) has valuation zero on
both mates by support, using \(z_1z_2,z_2z_1\) for a twisted pair.
For the first mate use the left multiplication identity
\[
          \Nm_{W/E}(g)^{16/[W:E]}=\Nrd(g)^4 .
\]
Even in an inseparable extension the valuation of a norm is the
residue-degree weighted sum of valuations, by computing cokernel
length on the completed integral closure and passing to fractions.

Hilbert 90 supplies \(a_1\in W^\times\) with \(a_1/a_1^\#=Z\).
The fixed idèle \(a_1/b\) has degree zero also over \(W_0\), since
a place of degree \(e\) gives \(\gcd(e,2)\) places of degree
\(e/\gcd(e,2)\) in the constant extension. On the constants a uniformizer acts by the \(q^e\)-power. Thus the
Artin symbol is trivial. By \cite[Proposition 28.3 and Theorem 28.4]{GCF}
we have
\(a_1/b=c_0 t_0t_0^\#\) with \(c_0\in W_0^\times\) and \(t_0\)
an idèle of \(W\). Set \(a_*=a_1/c_0\). We have obtained
\begin{equation}\label{eq:mult}
        a_*/a_*^\#=Z,\qquad t_0t_0^\#=a_*/b .
\end{equation}

\paragraph{An inverse on the prescribed compact subgroups.}
Send an ordinary pair to the twisted pair
\[
            \bigl(a_*(\gamma),\,t_0(\gamma)x\KK\bigr).
\]
By \eqref{eq:mult} the test argument is \(x^{-1}b(\gamma)x\).
It has split coordinates \((x_v^{-1}\gamma_v x_v,1)\) and preserves
the required lattices at nonsplit places, with inverse. Its value is
therefore the original test value. Its degree is zero, forcing the
representative \(t_0(\gamma)x\) to have degree zero as well.
The polynomial choices commute with rational transport, so the map
is well defined on orbits.

Suppose two images are equivalent via \(u\in L(F)\). Taking twisted
norms gives \(\gamma_2=u^{-1}\gamma_1 u\). The polynomial construction
then gives \(a_*(\gamma_2)=u^{-1}a_*(\gamma_1)u\), while twisted
equivalence has \(\theta(u)\) in the last position. Thus \(u=\theta(u)\).
Transporting \(t_0\) and intersecting \(\KK\) with \(G(\A_F)\) proves
injectivity.

For surjectivity start with a twisted pair. Evaluate the same choices
at \(g=\delta\theta(\delta)\), suppressing this evaluation in notation.
Set \(c=a_*^{-1}\delta\) and \(Y=t_0^{-1}y\). Since
\(\delta^*=g^{-1}\delta\), equations \eqref{eq:mult} give
\[
 c^*=c,\qquad c m^*c^{-1}=m^\#\quad(m\in W),\qquad
 C'=Y^{-1}c\theta(Y)=(y^{-1}by)^{-1}z .
\]
For the last identity use \(t_0 c t_0^*=t_0t_0^\#c\).
In particular \(C'^*=C'\). At a nonsplit place
\(y^{-1}by\) and its inverse preserve the chain, because
\(y^{-1}gy=z\theta(z)\) does. The second integral calculation on
\(\OO_{E_v}[C',C'^{-1}]\) gives \(C'=\kappa\kappa^*\) inside the linear
compact. At a split place \(y^{-1}by=(z_1z_2,1)\), so
\(C'=(z_2^{-1},z_2)\) and we may take \(\kappa=(z_2^{-1},1)\) since
\(z_2\in K_v\). These choices give \(\kappa\in\KK\) and
\(c=(Y\kappa)(Y\kappa)^*\) locally everywhere.

The descent action on \(G(E)=D^\times\) is \(\theta\).
The cocycle \(c\theta(c)=1\) therefore inflates to a locally
trivial class. Indeed at split places the restriction of the
inflated cocycle is already one. Lemma~\ref{lem:torsor} makes the class trivial. A trivializer
is defined over \(E\), since the inflated cocycle restricts to one
there. Write \(c=uu^*\) with \(u\in D^\times\). It follows that
\[
 x=u^{-1}Y\kappa\in G(\A_F),\qquad
 u^{-1}\delta\theta(u)=u^{-1}a_*u,\qquad
 \gamma=u^{-1}gu\in G(F).
\]
Indeed conjugation by \(u^{-1}\) transports \(\#\) on \(W\) to
\(*\), so it transports \(a_*,t_0\) as well. In particular
\(u^{-1}y\KK=t_0(\gamma)x\KK\). The corrected argument is
\(\kappa^{-1}z\theta(\kappa)=x^{-1}b(\gamma)x\). At nonsplit places its twisted
norm belongs to \(K_v\). At split places it is
\[
         (z_2,1)(z_1,z_2)(1,z_2^{-1})=(z_2z_1,1).
\]
Since \(z_2\in K_v\), left invariance gives \(f_v(z_2z_1)=f_v(z_1)\).
This step remains valid for a full division unit group since
\(z_2\) still lies in that group. Thus the inverse preserves each local value and hence each linear
combination of tests. This gives \(A_0(f)=\tr_{V_K}R(f)\) and proves \eqref{eq:trace}.
\end{proof}

\begin{corollary}\label{cor:othershore}
The term \(A_2(f)\) removed by the degree projection is the ordinary
trace at the adjacent type-three compact with the same finite tests.
\end{corollary}
\begin{proof}
Call the displayed degree-two idèle in the proof \(r_*\), so
\(j_\infty\theta(r_*)=r_*\). For the coordinate lattice \(\Lambda\)
in that basis, \(\Lambda'=r_*\Lambda^\vee\) replaces just the first
basis vector by its multiple by \(\pi\). It is the adjacent type-three
lattice and \(r_*\Lambda=\pi(\Lambda')^\vee\).
Thus \(r_*\KK r_*^{-1}\) is the new linear chain compact, still
\(\theta\)-stable. Substitute \(y=y'r_*\) in \(A_2\). The argument
becomes
\[
 y^{-1}\delta j_\infty\theta(y)
        =r_*^{-1}(y'^{-1}\delta\theta(y'))r_* .
\]
The representatives \(y'\) have exact degree zero. This bijects the
orbits and transports the compact unit, with the same volume since
the group is unimodular. The two vertex fixers also have equal volume,
each of index \(d\) over the edge fixer. The degree-zero proof at infinity used only
the full adjoint-stable chain order. Applying it to the new chain
proves the claim. Thus the unweighted twisted trace contains both
ordinary traces, even though the rank needed below is for type one.
\end{proof}

\section{The residual quotient and its two lines}\label{sec:comparison}

\subsection{The global input}
Decompose the full periodic right representation
\[
 \mathcal H=L^2\bigl(L(F)\langle j_\infty\rangle\backslash L(\A_F)\bigr)
        =\widehat{\bigoplus}_b\mathcal H_b
\]
into irreducible occurrences before applying \(\eps_0\). For existence, a
nonzero reducing space meets a compact level by smooth density.
Choose a simple summand for its finite-dimensional adjoint-closed
Hecke action there. Averaging translates back to the level gives
precisely that summand. Its closed group span is irreducible, since
in a reducing decomposition any part without level vectors is
orthogonal to every translate. Take a maximal orthogonal family
and apply the argument to its complement. The orthogonal projections \(E_b\)
onto the full invariant copies commute with every right translation
by unitarity. Put \(W_b=\mathcal H_b^{\KK}\), \(p_b=E_b|_{\VV}\).
Then \(\VV=\bigoplus_b W_b\), and we index only the finitely many
nonzero summands, counting each occurrence once.

We first describe the full transfer. In each copy use the inverse
of global Jacquet--Langlands \cite[Theorem 3.2]{BR} for the division
algebra of degree four over the positive-characteristic field \(E\).
It gives a discrete automorphic representation of \(\GL_4(\A_E)\)
with equality at every algebra-split place, including \(k'\).
The center modulo rational scalars and the period is compact since
the degree-zero idèle classes are compact. Thus the full copies have
the required discrete setting at unitary central character. We use
their smooth tensor factors \cite[p.~10]{BR}. The place \(k'\) is
inert over \(k\) but split for the algebra.

For clarity about the period, use the correspondence with a unitary
central character already trivial on \(j_\infty\).
The prime-field degree in \cite[\S3.1]{BR} has image \(2\nu\Z\)
on \(E\). Dividing it by \(2\nu\) gives the surjective degree over
the full constants. Equivalently the degree characters use
\((q^2)^{s\deg_E}\) in place of \(p^{s\deg_{\F_p}}\), with unchanged
local residue sizes. Thus the scalar period has degree one and
the Levi characters for blocks of sizes \(n_i\) satisfy
\(\prod z_i^{n_i}=1\). No further twist to impose this period is
needed.

More explicitly, the positive generator of the image of the
degree map must be used as the unit in the surjectivity statement
on p.~9 of \cite{BR}. In these coordinates the degree lattice
modulo the scalar is \(\Z^k/\Z(n_1,\ldots,n_k)\). The place
supporting the period is outside the division set. A central
character of a full copy is smooth, since it is trivial on the
central part of any compact open fixing a nonzero vector.
Integrating its squared norm over the remaining compact center
only contributes a finite factor. The smooth part is irreducible
by averaging a dense submodule at each finite level.
This verifies the discrete setting of \cite[\S\S3.2--3.4]{BR}
directly. We need no assertion of equality of local representations
at a division mate.

\paragraph{The discrete strings.}
Write \(\times\) for normalized upper parabolic induction and
\([s]\) for twisting by \(|\det|^s\). By the theorem in the
introduction of \cite[pp.~605--606]{MW}, with the function-field
modifications of \cite[IV, pp.~664--666]{MW}, each discrete transfer
has a repetition length \(r_b=r\in\{1,2,4\}\). It comes from one
unitary cusp \(\sigma\) of rank \(m=4/r\). In this section \(r\)
denotes the repetition length only. Starting with a repeated datum
\(\sigma_0\) giving the prescribed central character, the common
exponents preserving it are
\[
    s\in\frac{2\pi\mathrm i}{4\log(q^2)}\Z
          \pmod{\{s'\colon \sigma_0[s']\simeq\sigma_0\}}.
\]
Absorb the selected exponent once in \(\sigma=\sigma_0[s]\).
All comparisons below refer to this cusp. The centered exponents
\(t_j=(r+1-2j)/2\), \(1\le j\le r\), sum to zero.
Consequently the central character of the transfer is \(\eta^r\),
where \(\eta\) is that of \(\sigma\). In particular
\(\eta(j_\infty)^r=1\). On the compact degree-zero idèle classes
\(\eta\) is smooth and thus finite. As the period has degree one,
\(\eta\) has finite order everywhere.

At \emph{each} place \(w\), \cite[II.3, p.~647]{MW} specifies
\(J(\sigma_w,(1-r)/2,(r-1)/2)\). By \cite[I.1, I.11, pp.~607, 640]{MW}
this is the irreducible image of the normalized long intertwiner
from the descending product \(\mathop{\times}_{j=1}^r\sigma_w[t_j]\).
Length one gives the cusp itself. For length four this image is
the determinant character, by the character case of
\cite[I.5, p.~612]{MW} and \cite[\S\S3.1--3.2]{Ze}.
At length two put \(\tau'=\sigma_\infty\) and let \(\rho\)
be the transferred local representation at \(k'\).
We obtain an actual quotient
\begin{equation}\label{eq:arrow}
             I=\tau'[1/2]\times\tau'[-1/2]\twoheadrightarrow\rho .
\end{equation}

For completeness, the genericity in I.11 at length two follows
from the upper Fourier expansion. Translate a nonzero rank-two
cusp form so that its value at one is nonzero. Its restriction
to \(E\backslash\A_E\) in the upper unipotent has mean zero.
Thus a coefficient for \(\psi(bx)\), \(b\in E^\times\), is nonzero,
where \(\psi\) uses the sum of the absolute residue traces of
\(x\,dT\). Indeed partial fractions give the additive representatives
\(\prod_{w<\infty}\OO_w\times\pi\OO_\infty\).
For finite congruence exponents \(a_w\ge0\) of finite support
and infinity exponent \(M\ge1\), the characters from
\(v_w(b)\ge-a_w,\ v_\infty(b)\ge2-M\) including \(b=0\)
are trivial on the congruence subgroup and on \(E\) by residues.
By a common denominator their number is
\((q^2)^{\sum a_w\deg_E w+M-1}\), the size of the quotient.
They are distinct by local nondegeneracy. Slicing a pure tensor
with nonzero coefficient gives a Whittaker functional at each place.

\paragraph{The ordinary normalization.}
For the cusps of ranks two and four use
\cite[pp.~152--155, 157--159, VI.9, VI.10(i)]{LL}.
We get continuous irreducible systems with finite determinant,
the same unramified places and tempered local representations
at every place. Set \(T_w=Z^{\deg_E w}\) for the polynomial
variable here. With geometric Frobenius \(\Phi_w\), the reciprocal
local factor is
\(\det(1-T_w\Phi_w\mid U^{I_w})\) on the corresponding system \(U\).
This uses the inverse of the arithmetic Frobenius as on
p.~154 of \cite{LL}. One can fix all ordinary roots by pairing
with the trivial rank-one cusp, whose system is trivial by
unramified comparison and density. By VI.9(ii) this gives equality
of local factors even at ramified places. In \cite[B.5(iii)]{LL}
the condition for characters \(\mu,\chi\) is
\(\mu z^{v_w}=\chi^{-1}\). Thus the reciprocal factor when present
is \(1-(\mu\chi)(\pi_w)T_w\), and for a segment against a
singleton one uses the last character by B.5(ii).
At an unramified place the degree equals the rank, forcing
unramified singleton segments by B.5(i)--(iii). Their
uniformizer values are the geometric roots.

At a good spherical place of the transfer, lift a fixed vector
to the descending induction by compact averaging. Iwasawa
decomposition forces invariants in every inducing block. Normalized
induction therefore gives the roots of \(\sigma_w\) multiplied
by \(Q_w^{-t_j}\), with \(Q_w=(q^2)^{\deg_E w}\). At a split mate
these sizes equal \(Q_v\). In particular the shifts at length two
are \(Q_v^{\pm1/2}\). Trace products alone would lose a common
scalar and cannot establish the finite determinant used here.

\subsection{The linear compact at infinity}
In a basis of the type-one lattice the form has matrix
\(B'=\diag(\pi,1,1,1)\), by splitting off unit lines and rescaling
by unit norms. The reduction has rank three, and the trace
pairing finds a nonzero norm even in characteristic two. Set
\(Q=q^2\), and here write \(\OO\) for the integers of \(k'\).
\[
 C_0=\GL_4(\OO),\qquad b'=(B')^{-1},\qquad C_1=b'C_0(b')^{-1},
       \qquad C_{01}=C_0\cap C_1=\KK_\infty .
\]
The automorphism \(\theta(g)=(B')^{-1}\bar g^{-t} B'\) exchanges
\(C_0,C_1\). In \(C_0\), \(C_{01}\) is the inverse image of the
stabilizer of the first residue line.

\begin{proposition}\label{prop:localimage}
In every contributing length-two occurrence,
\(\rho^{C_{01}}=\rho^{C_0}\oplus\rho^{C_1}\), with both summands
lines.
\end{proposition}
\begin{proof}
Lift a nonzero \(C_{01}\)-invariant through \eqref{eq:arrow}
by averaging over \(C_{01}\).
The two classes for the upper \((2,2)\) parabolic are represented by
\(1\) and \(w=(13)(24)\), according to the residue line position.
Indeed the upper off-diagonal block clears the first component
when the projection to the second plane is nonzero.
At either representative the stabilizer contains the full integral
group on the block missing the line. At a nonzero evaluation, slicing
the other tensor factor gives a nonzero vector fixed by this group.
Hence \(\tau'\) is spherical. Its two normalized roots have
modulus one by \cite[VI.10(i)]{LL}. Thus
\(\tau'=\chi_1\times\chi_2\) for unramified unitary characters,
possibly equal. Indeed this product is irreducible for unlinked
singletons \cite[\S\S1.11(a), 4.1--4.2, 9.7(a)]{Ze} and has the given spherical
character. The spherical simple is determined by that character.
Specialize compact induction of the trivial compact type at this
character. The resulting module is generated by a fixed line by
averaging, and the sum of all proper submodules has zero average.
It therefore has a unique simple quotient.

In the product description in \cite[I.11, p.~640]{MW} the
two square-integrable data are the characters \(\chi_i\)
with real exponents zero. Applying the same character case
of I.5 to the two factors gives
\begin{equation}\label{eq:image}
       \rho\simeq S=(\chi_1\circ\det)\times(\chi_2\circ\det).
\end{equation}
This uses the image of the specified intertwiner, even for equal
characters. Put \(\alpha_i=\chi_i(\pi)\).
Both characters and the half-modulus are trivial on the
integral stabilizers. Thus in \(S\) each of the two parabolic
classes carries one free scalar.
Iwasawa gives \(S^{C_0}=\C v\), hence \(S^{C_1}=\C R(b')v\).
Normalize \(v(1)=1\). The half-modulus on blocks
\(A,B\) is \(|\det A|\,|\det B|^{-1}\).
At \(1,w\) the two columns are
\[
               \begin{pmatrix}
                  1& Q/\alpha_1\\ 1&Q^{-1}/\alpha_2
               \end{pmatrix}.
\]
Indeed \(wb'w^{-1}\) dilates coordinate three. The unequal
absolute values in the second column prove independence even when
\(\chi_1=\chi_2\). This proves the asserted direct sum.
\end{proof}

\subsection{Both orders of the trace}
Let \(r_b\) be the repetition length of copy \(b\), and put
\[
 \mathcal L_i=\mathcal H^{\KK^\infty C_i},\qquad
 W_{bi}=E_b\mathcal L_i=W_b\cap\mathcal L_i\quad(i=0,1).
\]
The equality follows from equivariance of the full projections.
For \(r_b=2\) with the spherical quotient, tensoring the two local lines with the finite fixed
vectors gives \(W_b=W_{b0}\oplus W_{b1}\).
Writing \(d_b\) for the finite fixed dimension of the copy,
each summand has dimension \(d_b\), so \(\dim W_b=2d_b\)
independently of the multiplicity of the isomorphism class.

\begin{proposition}\label{prop:cancel}
For every admissible \(T=\RR(\ff)\), every occurrence of length two with local quotient \eqref{eq:image} and each \(l=0,1,2,3\),
\[
 \tr_{W_b}(p_b M_l T\Theta|_{W_b})
       =\tr_{W_b}(p_b\Theta M_l T|_{W_b})=0 .
\]
Thus \(\sum_{r_b=2}\tr_{\VV}(p_b\eps_0 T\Theta)=0\).
\end{proposition}
\begin{proof}
The pullback \(\Theta\) exchanges \(\mathcal L_0,\mathcal L_1\)
by finite-level stability and the lattice exchange at infinity.
Each \(M_l\) preserves both by compact degree zero. So does \(T\),
since it preserves the finite level and the averaging unit at
\(C_{01}\) is the identity on each of these two spaces. Thus
\begin{align*}
 W_{bi}&\xrightarrow{\ \Theta\ }\mathcal L_{1-i}
       \xrightarrow{\ M_lT\ }\mathcal L_{1-i}
       \xrightarrow{\ E_b\ }W_{b,1-i},\\
 W_{bi}&\xrightarrow{\ M_lT\ }\mathcal L_i
       \xrightarrow{\ \Theta\ }\mathcal L_{1-i}
       \xrightarrow{\ E_b\ }W_{b,1-i}.
\end{align*}
In each row we project only at the end, allowing the copy to move
and return. The two diagonal blocks are zero in an adapted basis.
The off-diagonal blocks may be nonzero, and the two summands need
not be orthogonal. For any endomorphism \(D'\) of \(\VV\),
\(\tr_{\VV}(p_bD')=\tr_{W_b}(p_bD'|_{W_b})\). Sum the first
vanishing over the indicated copies and average over \(l\).
\end{proof}
\subsection{The four Frobenius moduli for a cusp}\label{sec:fourth}
\begin{lemma}\label{lem:blocks}
An irreducible tempered representation of \(\GL_4(k')\) with \(C_{01}\)-fixed
vectors has unramified character segments of lengths \(1+1+1+1\)
or \(2+1+1\).
\end{lemma}
\begin{proof}
The compact contains an Iwahori subgroup. Thus the
supercuspidal support of the representation consists of unramified characters
\cite[\S6, before Definition 6.2]{Ha}, \cite[\S1.10]{Ze}.
Indeed for the split diagonal torus, weakly unramified means
trivial on integral units. Uniqueness of supercuspidal support
applies to the resulting unramified principal-series subquotient.

By \cite[Theorem B.4 and the definition before B.6]{LL}, a tempered
factor is a quotient of normalized induction of segments centered
at unitary characters. The ascending single-segment quotient is
a twisted Steinberg block \cite[\S\S9.1--9.2]{Ze}. The ascending
subrepresentation in \cite[\S3.2]{Ze} is a determinant character.
Lift the compact-fixed vector to the induction by exact averaging.
For a line stabilizer the double classes are indexed by the first
step of the ordered block flag containing the residue line. A diagonal
block moves its last nonzero component to a coordinate and the upper
off-diagonal blocks clear earlier components. At that representative
the intersection with the Levi contains full integral groups on
every other block and a line stabilizer on the selected block.
Nonzero evaluation forces these invariances.

For \(\St_m\) with \(m>1\), after removing the unramified twist, use unnormalized induction of constants
from the Borel. Every pullback from a proper coarser flag dies
in the simple quotient. Indeed the ascending characters are
pairwise distinct and the induced module has a unique maximal
proper submodule \cite[\S2.10]{Ze}, which contains each of these
proper submodules. The single full
integral invariant comes from a coarser flag. With a line stabilizer,
the space before quotient is \(\C^m\) by line position. Forgetting
step \(i\) gives the hyperplane \(x_i=x_{i+1}\). For \(m\ge3\)
two such hyperplanes span the whole space. Thus at most one block
can have length two, and none can be larger.
\end{proof}

For a length-one copy use the cusp with finite central character above.
By \cite[Theorem VI.9(i)]{LL} it gives a continuous irreducible
four-dimensional representation \(U\) of \(\ggE\) with finite
determinant and matching good Satake values. Apply
\cite[Theorem VI.9(ii)]{LL} to this global cusp and the trivial
global character of \(\GL_1\) at \(E_\infty\), a degree-one place
over \(\F_{q^2}\).
The reciprocal local factor is the polynomial
\[
             \det(1-ZU(\phi)\mid U^{I_\infty}),
\]
where \(I_\infty\) is inertia at \(k'\)
\cite[p.~154]{LL}. Here \(\phi\) lifts geometric Frobenius, and the local variable is \(Z\). By \cite[Theorem B.5(i)--(iii)]{LL}, pairing
an unramified segment with the singleton picks the last character
of the segment. Each unitary singleton gives modulus one, while a
centered length-two segment gives \((q^2)^{-1/2}=q^{-1}\).
Lemma~\ref{lem:blocks} leaves either four unitary moduli or three
visible moduli \(q^{-1},1,1\). In the latter case finite determinant
forces the fourth modulus to be \(q\). In particular
\begin{equation}\label{eq:cusp}
     \dim U^{I_\infty}\ge3,\qquad
     a(U)=\{0,0,0,0\}\quad\text{or}\quad\{-1,0,0,1\}.
\end{equation}

\section{Joint Hecke values and the spectral bound}\label{sec:band}

Fix the first mates before choosing any test. A
prolongation of a good split place to \(\bar F\) determines a mate
\(w\) of \(E\) and a geometric Frobenius \(\Fr_w\) up to inertia.
Only unramified tests will be used there.

\begin{lemma}\label{lem:density}
The mates may be chosen before any Hecke tests so that their
Frobenius elements, with conjugates under \(\ggE\), are dense in
\(\ggE\).
\end{lemma}
\begin{proof}
Enumerate the finite Galois extensions \(D'/F\) in \(\bar F\)
containing \(E\), together with the elements \(\eta\) of
\(\Gal(D'/E)\). List these countably many pairs with infinite
repetition. At each step choose a fresh good split place unramified
in \(D'\) and a prolongation giving \(\eta\) in this
quotient. Assign the remaining mates arbitrarily. Keep these choices for all tests and levels.

Here is the existence argument with the constants included. If
\(D'\) has full constants \(\F_{q^c}\), write the action of
\(\eta^{-1}\) on them as the \(q^b\)-power. Take arbitrarily large
\(m\equiv b\bmod c\). The automorphism \(\eta^{-1}\) extends fixing
\(F\F_{q^m}\), since its intersection with \(D'\) is
\(F\F_{q^{\gcd(c,m)}}\). On the enlarged constants of degree \(\operatorname{lcm}(c,m)\)
it acts by
the \(q^m\)-power. Kosters' estimate \cite[Corollary 1.3]{Ko}
over \(\F_{q^m}\) gives total weight at least
\[
                (q^m+1-2gq^{m/2})/s_0
\]
for rational places with this arithmetic Frobenius, where \(g\)
is the genus upstairs and \(s_0\) the order of the
geometric group. Both are unchanged under constant extension.
Each weight is at most one.
Proper subdegrees
account for at most
\(\sum_{e\le m/2}(q^e+1)=O_q(q^{m/2})\) points. Ramified,
previously used and other excluded places cost \(O(1)\) for the
current step. A remaining point descends with residue field \(\F_{q^m}\),
so restriction preserves its arithmetic Frobenius. Here \(c\) and
\(b\) are even since \(\eta\) fixes \(E\). The place thus splits
in \(E\), with mate degree \(m/2\) and unchanged residue field.
Conjugate the prolongation to realize \(\eta^{-1}\) and invert for
geometric Frobenius. Every open subgroup of \(\ggE\) contains the
intersection with an open normal subgroup over \(F\). Thus every
coset in a cofinal system of finite quotients has been met.
\end{proof}

Recall that \(b_V\) is the character of \(\End V\).
For a simultaneous vector with parameter \(R_\Pi\) giving the
good Satake polynomials, the scalar
of \(h_v\) is
\begin{equation}\label{eq:satake}
       c(v)=\Big(\sum_i\xi_i\Big)\Big(\sum_i\xi_i^{-1}\Big)
            =b_{R_\Pi}(\Fr_w),
\end{equation}
where the \(\xi_i\) are normalized Satake roots.
Indeed in the four pivot positions the counts \(Q_v^{4-i}\)
times the half-moduli \(Q_v^{-(5-2i)/2}\) each give \(Q_v^{3/2}\).
The opposite coset reads inverse roots. The last equality uses split compatibility
\cite[Theorem 12.3]{VL} for the same occurrence.
The lifted test on a comparison copy reads the same polynomial on
the chosen mate. A change of splitting coordinates by an inner
automorphism or contragredient, a common degree twist, or simultaneous
inversion of the roots leaves this polynomial unchanged.

\subsection{Joint rank on the whole space}
Let \(c\) be any simultaneous system of the \(h_v\) on \(V_K\)
and \(m_K(c)\) its eigenspace dimension. Write \(c_b\) for the
lifted system on \(W_b\). At each good mate the local spherical
fixed space is a line and the other mate carries the compact unit,
so the tests act by scalars on \(W_b\). For example the line
assertion follows from simplicity of the compact-fixed Hecke module
by averaging translates, and commutativity since transpose reverses
convolution and fixes the elementary-divisor double cosets.

The commuting self-adjoint families on the two finite spaces
together have only finitely many distinct joint systems. For each
other system \(c'\) in this union take a coordinate \(v(c')\) where
it differs from \(c\), and set
\[
 B(X)=\prod_{c'\ne c}
       \frac{X_{v(c')}-c'(v(c'))}{c(v(c'))-c'(v(c'))},\qquad
 f_0=B((h_v)_v),\qquad f=f_0^* * f_0 .
\]
Use the compact unit for the empty product. Each factor has nonzero
denominator. By evaluation and the lift's compatibility with
products and adjoints, \(R(f)\) and \(T_c=\RR(\ff)\) are the
orthogonal joint projections on their respective spaces, including
the zero projection if the system is absent from the second.

Cycle the trace on \(\VV\) before inserting any \(p_b\). By
\eqref{eq:trace}, with \(D_{bl}=p_b\Theta M_l|_{W_b}\),
\begin{equation}\label{eq:rankmean}
\begin{aligned}
 0<m_K(c)
 &=\tr_{V_K}R(f)=\tfrac14\sum_{l=0}^3\tr_{\VV}(\Theta M_l T_c)\\
 &=\tfrac14\sum_{l=0}^3\ \sum_{b:\,c_b=c}\tr_{W_b}D_{bl}\\
 &\overset{\text{quotient}}{=}\tfrac14\sum_{l=0}^3\ \sum_{\substack{b:\,c_b=c\\r_b\in\{1,4\}}}
                              \tr_{W_b}D_{bl}.
\end{aligned}
\end{equation}
In the second line the projection acts first on each input copy.
The third uses the quotient \eqref{eq:arrow}, its description
\eqref{eq:image} for contributing copies of length two, and
Proposition~\ref{prop:cancel} in the second order.
In particular one surviving copy matches the entire system.
No positivity of individual traces is assumed. Commuting \(T\)
with \(p_b,M_l\) and cycling on the full space would relate
\(\tr(p_b M_lT\Theta)\) to \(\tr(p_b\Theta M_{-l}T)\).
The sign change explains why the two same-index assertions were
proved separately.

For a normalization check, the four lines \(\C\omega^a\) really
occur. Their characters are distinct since a single entry \(\pi\)
on the diagonal at infinity realizes degree one. With the unit test
\(M_l\Theta\) sends \(a\) to \(l-a\), whereas \(\Theta M_l\) sends
it to \(-l-a\) modulo four. Both trace lists on their sum are
\(2,0,2,0\), with mean one. Each line contributes \(1/4\).
At \(a=1,3\) the first order moves the line under \(\Theta\)
and returns it under \(M_2\). Projecting immediately after
\(\Theta\) would change the mean to \(1/2\).

\begin{proposition}\label{prop:survive}
Suppose a continuous four-dimensional \(R_\Pi\), unramified at the
chosen good mates, gives by \eqref{eq:satake} a system occurring
jointly in \(V_K\). Then there is a continuous
four-dimensional comparison \(U\) on \(\ggE\) with
\begin{equation}\label{eq:characters}
             b_{R_\Pi}(g)=b_U(g)\qquad(g\in\ggE).
\end{equation}
It is either the cuspidal comparison of \eqref{eq:cusp} or a sum of
constant-field characters with \(a(U)=\{-3,-1,1,3\}\).
\end{proposition}
\begin{proof}
Choose a surviving copy in \eqref{eq:rankmean}. For length one use
Section~\ref{sec:fourth}. For length four take characters sending
degree-one geometric Frobenius over \(E\) to \(q^{-3},q^{-1},q,q^3\).
They are continuous since these are \(\ell\)-adic units. Indeed
powers extend from \(\Z\) to \(\widehat{\Z}\) in the compact unit
group. The normalized roots of a determinant character are
proportional to \(Q_v^{-3/2},Q_v^{-1/2},Q_v^{1/2},Q_v^{3/2}\)
by constants in Borel induction. Since \(Q_v=q^{2\deg_E w}\),
the trace product again agrees on the prescribed Frobenius elements.
Use Lemma~\ref{lem:density} and continuity of both class functions
in the coefficient field before the identification with \(\C\).
\end{proof}

\subsection{One trace and the exceptional absolute value}

\paragraph{The first test.}
Keep the first two lines of \eqref{eq:rankmean}. For each matching
copy the proof of Proposition~\ref{prop:survive} gives
\eqref{eq:characters} individually if its length is one or four.
For length two, take the continuous rank-two representation
\(V=U_\sigma\) of the cusp from \cite[VI.9(i)]{LL} and put
\[
               U=V\otimes(\zeta\oplus\zeta^{-1}).
\]
The centered good shifts again give \eqref{eq:characters} by
density. This much needs neither the third line of
\eqref{eq:rankmean} nor the local factor of \(\sigma\) at infinity.

Here and below \(x=\lambda^2/\beta-2\) as in
Proposition~\ref{prop:forced}. An open outlier has \(2<x<H_q\). Hence
\begin{equation}\label{eq:separate}
  (2+C_q)^2<b_{R_\Pi}(\phi)<(H_q+C_q)^2 .
\end{equation}
By \eqref{eq:cusp}, for length one both the trace and its dual
have absolute value at most \(2+C_q\), by the triangle inequality.
For length four their product is the right endpoint. Every match
therefore has length two. This is the only infinity separation
needed to prove the closed band by either method. It suffices that
\(\lvert b_{R_\Pi}(\phi)\rvert>(2+C_q)^2\) and
\(b_{R_\Pi}(\phi)\ne (H_q+C_q)^2\).

It follows already from the last line of \eqref{eq:rankmean}
that no such outlier exists. It is useful to derive the exact
requirements on a match independently of cancellation.

\begin{proposition}\label{prop:exceptional}
If an open outlier has a length-two match then
\(|\lambda|=q(q+1)\), and the two rank-two roots at infinity
are equal.
\end{proposition}
\begin{proof}
Keep the same match for the system from
Propositions~\ref{prop:occurrence} and~\ref{prop:forced}, using
Section~\ref{sec:larger} if a depth vanishes. Let \(t\) be the
ratio of the two eigenvalues of \(V(\phi)\), in either order,
and write \(h'=t+t^{-1}\), \(C=C_q\). The two tests give
\begin{align*}
 (x+C)^2 &= C^2(2+h'),\\
 (x^2+C^2-4)^2&=(C^2-2)^2(h')^2 .
\end{align*}
Indeed the shift contribution to the first trace product is
\(C^2\) and to the second it is \((C^2-2)^2\).
Eliminating \(h'\) gives
\begin{equation}\label{eq:branches}
 (x-C)(x-H_q)=0
 \quad\text{or}\quad (x+C)((C^2-1)x-C)=0 ,
\end{equation}
since \(H_q=C^3-3C\). The second equation has no root in
\([2,H_q]\). The root \(H_q\) in the first equation means
valency. Thus \(x=C\) and \(h'=2\), giving \(t=1\) exactly.
This argument at infinity does not need the rank-two determinant.
Substitution in \eqref{eq:spherical} gives
\[
  |\lambda|=q(q+1),\quad q(q+1)-2q^{3/2}=q(\sqrt q-1)^2,\quad
  d-q(q+1)=(q-1)^2(q+1).
\]
The two tests alone cannot exclude this value. Equal rank-two
roots reproduce all ordered ratios at \(z=q\). With just the
first test, every \(2<x<C\) gives \(-2<h'<2\), realized by
a ratio of modulus one. These are local possibilities only.
\end{proof}

\begin{lemma}\label{lem:end}
At either band edge, every length-one match has infinity
Frobenius eigenvalues
\[
                      \xi(q,1,1,q^{-1}),\qquad |\xi|=1 ,
\]
where \(\xi\) is a root of unity. At either edge there is
a length-one match if the eigenvalue occurs.
Using the two standard infinity tests and \eqref{eq:characters}
on all powers of \(\phi\), every match in the closed band,
including zero, has length one with a length-two Steinberg
block and two singletons at infinity. At the valencies the last
line of \eqref{eq:rankmean} and the length-one bound give a
surviving length-four comparison.
\end{lemma}
\begin{proof}
At the edge \(x=2\) and \eqref{eq:firstpower} is equality in
the length-one bound. Four unit moduli give at most \(16\),
strictly less than \((2+C_q)^2\). Thus \eqref{eq:cusp} forces
the mixed case. Both triangle inequalities are equalities, so
all four eigenvalues have a common phase. The determinant is
\(\xi^4\) and has finite order. Length four is excluded by the
strict upper bound and Proposition~\ref{prop:cancel} eliminates
the contribution of length two.
For the full closed band use \eqref{eq:branches} with
\(-2\le x\le2\). Since \(C=C_q>2\), the sole candidate for a
length-two match is
\[
       x=\frac{C}{C^2-1}=\frac{q(q^2+1)}{q^4+q^2+1}.
\]
But \(q^3(2+x)\) would be rational and nonintegral. The denominator
is coprime to \(q\) and to \(q^2+1\), whereas \(\lambda^2\) is an
algebraic integer by integral adjacency. Length four is again too
large. In the all-unit case of length one, write the four
eigenvalues as \(s_j\) and consider the standard two-test version.
The roots for \(R_\Pi\) include \(q,q^{-1}\), so that equality
of all endomorphism characters on powers would give a ratio
of modulus \(q^2\) among the \(s_j\). Indeed Newton's identities
on the first sixteen powers recover the ordered ratios with
multiplicities by triangularization. This rules out the all-unit case.
At valency the first test alone excludes length one and the
quotient cancels length two.

Independently of induction let \(S_j\) sum over distance \(2j\)
on the tree, \(S_0=I,\ S_1=D_2\). Counting paths gives
\[
 S_1 S_j=S_{j+1}+(\beta-1)S_j+
 \begin{cases}
 \beta d I & j=1,\\
 \beta^2 S_{j-1}& j\ge2 .
 \end{cases}
\]
For a prescribed endpoint, the first two edges follow the geodesic,
follow it and branch, or leave it immediately. There are respectively
\(1,\beta-1,\beta^2\) choices in the three distance classes, with
\(d\beta\) at the origin. On the spherical character the recurrence
has polynomial \(X^2-(\lambda^2-2\beta)X+\beta^2\).
Its roots are \(\beta z,\beta/z\). They coincide at \(\beta\) at
the band edges and at \(-\beta\) at zero. At valency they are
\(\beta^2,1\). This checks the double roots and normalization
in \eqref{eq:spherical}. A local Steinberg block within a cusp is
distinct from a global residual string. The argument leaves
occurrence of the edges open.
\end{proof}

\paragraph{Counting one sign.}
For \(a>0\) the restriction in Section~\ref{sec:occur} counts
the same shore solution space once for each sign of \(a\).
The joint rank \(m_K(c)\) imposes neither the infinity equation
nor the restriction to that component. At \(a=0\) the two kernels
of the rectangular block and its adjoint must instead be taken
separately. In \eqref{eq:spherical}, \(z=-1\) gives zero.
The normalizations at \((h,1,1)\) are as follows.
\begin{center}
\small
\begin{tabular}{@{}lll@{}}
\toprule
Operation & Factor & Effect\\
\midrule
Pullback to \(Y_h\) & \(1/c_6\) & Isometry on \(c_6^2\)-point fibres\\
Average over \(K/\jet\) & \(q^{-8(4\lceil h/4\rceil-h)-144}\) & Restore \(K\)-invariance\\
Average over the \(M_l\) & \(1/4\) & Select degree zero modulo four\\
Trace of \(R(f)\) & \(1\) & Count the joint system on all components\\
\bottomrule
\end{tabular}
\end{center}

\section{The full unit group at one mark}\label{sec:aux}

We now give a second test of the same joint system. It applies
whether or not the factor of length two at infinity is known.
Let \(v\) be a mark of depth zero in \(\mathbf t\) and let \(w\)
be its first mate. Thus \(E_w=F_v\). Put \(Q_w=q^{\deg v}\),
and use a lift \(\Phi_w\) of geometric Frobenius and inertia
\(I_w\) in the decomposition group at \(w\). Write \(Q=Q_w\) and
\[
             S=Q^{1/2}+Q^{-1/2},\qquad L=Q+Q^{-1}.
\]
Thus \(Q=q^6\) and \(\zeta(\Phi_w)=q^3\) at a sextic,
since its mate has degree three over the full constants.

\begin{lemma}\label{lem:calibrate}
For the copy in Proposition~\ref{prop:occurrence} carrying
\eqref{eq:keep}, the marked comparison gives
\begin{equation}\label{eq:calibrate}
                     b_{R_\Pi}(\Phi_w)=S^2 L^2 .
\end{equation}
It suffices to identify this scalar with that of the constants.
No other element of the local Weil group is needed.
\end{lemma}
\begin{proof}
At \(v\) the unitary group is \(D_w^\times\). The full unit
group is normal with quotient \(\Z\) by the division valuation.
Its fixed space contains \(y\) and is invariant under all adelic
translations, hence equals \(\Pi\). A division uniformizer
normalizes the jet and acts on the finite-dimensional \(\Pi^J\).
Its action on \(\Pi\) commutes with every translation since the
local image is abelian. The translates of an eigenvector span
\(\Pi\), proving the local action is a character. It is trivial
on \(\SL_1(D_w)\).

The constants of Section~\ref{sec:infty} have
\(b_{R_0}=b_{U_{\rm triv}}\). At \(\Phi_w\) the four eigenvalues
for \(U_{\rm triv}\) are \(Q^{\pm3/2},Q^{\pm1/2}\) with sum \(SL\).
The derived inclusion \(\SL_1(D_w)\to D_w^\times\) induces an
isomorphism on adjoint groups, as one sees after splitting.
Both restrictions contain the trivial representation. The
projective parameter rule \cite[IX.0.5(v)]{FS} gives identical
local semisimple projections in \(\mathrm{PGL}_4\). This uses
neither smoothness of the order-four center nor surjectivity
on rational points. The endomorphism trace factors through that
projection and survives semisimplification and contragredience.
Apply the single test of Section~\ref{sec:infty} at \(\Phi_w\)
to these two embeddings. The divisor already has positive length
at \(v\), and the local dual action is trivial since the quadratic
pair splits. This proves \eqref{eq:calibrate}.
\end{proof}

There is also a direct check by twisting. The local character
is \(\mu\circ\Nrd\), with \(\mu\) the unramified character
whose uniformizer value is its value on a division uniformizer.
By \cite[IX.0.5(ii), p.~333]{FS} twisting the trivial representation
by this character multiplies the parameter by a central scalar
at each Weil element. This proves the same identity.

\subsection{The rank-two local calculation}
\begin{lemma}\label{lem:ranktwo}
Let \(V=U_\sigma\) correspond to a rank-two cusp of finite
central character, \(U=V\otimes(\zeta\oplus\zeta^{-1})\), and
let \(t\) be the ratio of the two eigenvalues of \(V(\Phi_w)\).
Then
\begin{equation}\label{eq:visible}
 |t|=1\quad\text{or}\quad t=Q^{\pm1},\qquad
 b_U(\Phi_w)=S^2(2+t+t^{-1})\in [0,4S^2]\ \cup\ \{S^4\}.
\end{equation}
To exclude the specific value \(S^2L^2\), it suffices, when
\(t=Q^{\pm2}\), to expose the larger eigenvalue by one finite
twist and bound its modulus strictly below \(Q\).
\end{lemma}
\begin{proof}
The trace identity follows by multiplying the two traces of
the tensor factors. In particular equality to \(S^2L^2\) says
\[
           t+t^{-1}=Q^2+Q^{-2},\qquad
           (t-Q^2)(t-Q^{-2})=0 .
\]
We explain why no assumption on the inertia of the graph
parameter is needed.

\paragraph{An elementary inertia alternative.}
Work on the local decomposition group. By continuity choose
an open normal subgroup mapping into matrices \(1+A\) with
maximum entry norm \(\|A\|_\ell<1\). Its intersection with
wild inertia acts trivially. Indeed the \(p^j\)-th powers of
a pro-\(p\) element tend to one, whereas
\(\|(1+A)^p-1\|_\ell=\|A\|_\ell\) for \(A\ne0\) in this range
by the binomial expansion and \(\ell\ne p\).
For inertia \(i\) in that subgroup, the tame inertia relation
therefore gives
\[
 V(\Phi_w)^{-1} V(i) V(\Phi_w)=V(i)^Q .
\]
Here arithmetic Frobenius acts by the \(Q\)-th power on tame
inertia and the error belongs to the same normal subgroup.
Consequently the two eigenvalues of \(V(i)\) are permuted by
the \(Q\)-th power and satisfy \(X^{Q^2-1}=1\). Shrink the
subgroup to exclude the finitely many nonidentity roots.
Its inertia matrices are now unipotent.

If a nonidentity matrix \(1+N\) remains, \(N^2=0\) and the
display gives \(\operatorname{Ad}(V(\Phi_w))N=Q^{-1}N\).
The adjoint eigenvalues are \(1,1,t,t^{-1}\) by triangularization,
so \(t=Q^{\pm1}\). Otherwise inertia has finite image. In this
case suppose \(|t|\ne1\). A positive power of \(V(\Phi_w)\)
centralizes the finite image, and still has distinct eigenvalues.
Thus inertia preserves each Frobenius eigenline, acting by
a finite character. Each character is invariant under the
decomposition group, since inertia and the Frobenius lift
topologically generate it.

\paragraph{Making one line visible.}
The determinant has modulus one by the ordinary normalization
in Section~\ref{sec:comparison}. Let \(\alpha\) be the inertia
character of the eigenline with larger modulus, say \(M>1\).
The character \(\alpha^{-1}\) extends locally by assigning value
one to \(\Phi_w\). The procyclic powers of this lift give a
section of the quotient onto \(\widehat{\Z}\), and invariance
gives multiplicativity. Use local reciprocity \cite{LCF} in the
geometric convention to prescribe its unit character. There is
a global finite-order idèle class character \(\chi\) of \(E\)
with this unit restriction. Indeed
\[
 E^\times\backslash\A_E^\times\simeq
 \left(\prod_{w'}\OO_{w'}^\times\right)/\F_{q^2}^\times
           \ \times\ \Z .
\]
A rational uniformizer splits degree, degree-zero divisors on
the line are principal and rational units are constants.
At a different rational place use the inverse character on
constants composed with reduction. Take the other unit
characters and the degree character trivial. This prescription
works also when \(w\) has degree one. The resulting value on
the local uniformizer may change but has modulus one.

Use compatible reciprocity \cite[Theorem 27.2]{LCF}, \cite[Proposition 28.3, Theorems 28.4 and 28.7]{GCF}, inverting the Artin maps together to use geometric Frobenius, so the finite Galois
character \(U_\chi\) restricts to \(\alpha^{-1}\) on inertia.
This is also the normalization of the rank-one
correspondence in \cite[VI.9(i)]{LL}. The finite character furnished by it corresponds
under reciprocity to an idèle character agreeing on uniformizers
at all common good places. Their ratio factors through the finite
set of other local groups and is trivial on rational elements,
hence trivial by weak approximation.

The reciprocal polynomial at \(w\) in the tensor convention is
\begin{equation}\label{eq:polynomial}
            \det(1-T_w\Phi_w\mid(V\otimes U_\chi)^{I_w})
\end{equation}
with \(T_w=Z^{\deg_E w}\) by \cite[VI.9(ii), pp.~154, 158]{LL}. The chosen line lies in this
invariant space and supplies the factor \(1-\gamma T_w\) with
\(|\gamma|=M\). Normality of inertia gives stability. We use
the eigenvalue \(\gamma\). The polynomial vanishes at \(1/\gamma\).
For the same conclusion it suffices to use the trivial rank-one
test for the cusp \(\sigma\otimes(\chi\circ\det)\). Twisting
preserves cuspidality and gives central character \(\eta\chi^2\)
of finite order. Its irreducible Galois representation agrees
with \(V\otimes U_\chi\) by the ordinary good Satake twist,
density off any finite set and equality of irreducible characters.
For the last implication apply finite-dimensional character
theory to the algebra spanned by the joint image. Equality of
endomorphism traces alone would lose the twisting character.

\paragraph{The visible modulus.}
Against a unitary singleton the tempered rank-two list
\cite[VI.10(i), B.4--5]{LL} gives one modulus-one eigenvalue
per unramified twisted singleton, or the last character of a
centered Steinberg pair of modulus \(Q^{-1/2}\) when the
twisted segment is unramified. A rank-two supercuspidal has
trivial factor against a character. Thus \(M\le1\), a
contradiction. This proves the alternative in \eqref{eq:visible}
and the displayed range, since \(2+Q+Q^{-1}=S^2\). In the
specific excluded case finite inertia is forced and \(M=Q\).
Only the strict inequality stated in the lemma is then needed.
\end{proof}

\paragraph{How much normalization is needed.}
For a general numerical exclusion, even \(|\gamma|\le Q^{1/2}\)
on the larger line gives \(\max(|t|,|t|^{-1})\le Q\) and hence
\(|b_U(\Phi_w)|\le S^4\). This last bound is attained locally. A tame unipotent representation with
\(\Phi_w=\diag(Q^{-1/2},Q^{1/2})\) and
\(i\mapsto1+t_\ell(i)E_{12}\) for a tame \(\ell\)-coordinate
has the required Frobenius conjugation and visible modulus
\(Q^{-1/2}\). If determinant normalization is withheld but the
factor comparisons are retained, twist off the two finite
inertia characters separately. The two exposed moduli then
lie in \([Q^{-1/2},1]\) and cannot have ratio \(Q^2\).
The finite central character condition for applying the
cuspidal correspondence is separate.

\begin{proposition}\label{prop:nomatch}
No system of a summand in Lemma~\ref{lem:calibrate} matches a
periodic length-two copy at the positive level.
\end{proposition}
\begin{proof}
Good shifts and density would give \(b_U=b_{R_\Pi}\).
Equation~\eqref{eq:calibrate} contradicts
Lemma~\ref{lem:ranktwo}, since \(L>S\) for \(Q>1\).
More generally it suffices that the single marked value lie
outside the set in \eqref{eq:visible}. In particular the strict
inequality \(|b_{R_\Pi}(\Phi_w)|>S^4\) suffices with the weaker
bound above. The mark and infinity tests concern one and the
same good system.
\end{proof}

\paragraph{An independent check by weights.}
The unramified roots of the rank-two cusp have modulus one,
so \(V\) is pure of weight zero on an open curve.
Deligne's monodromy theorem
\cite[1.6.1, 1.7.2--4, 1.8.4]{Del}
makes the graded piece of index \(i\) at \(w\) pure of weight
\(i\). If the nilpotent operator vanishes, both moduli are one,
even with nontrivial finite inertia. Otherwise the operator is
nonzero of rank one and conjugation by geometric Frobenius
scales it by \(Q^{-1}\). This gives \(t=Q^{\pm1}\) directly.
Thus \eqref{eq:visible} also follows without a character extension.

\subsection{Proof of the main theorem}
\begin{proof}[Proof of Theorem~\ref{th:main}]
Make the choices in Theorem~\ref{th:progressions} and
Lemma~\ref{lem:fixed} once. Propositions~\ref{prop:lower}
and~\ref{prop:indices}, Corollary~\ref{cor:both} and
Proposition~\ref{prop:target} give the graph and order assertions.
The logarithm in \eqref{eq:size} multiplied by \(8/5\) is
\(4h+O_q(1)\). Corollary~\ref{cor:frobsharp} and
Lemma~\ref{lem:powers} give the exact cycles and their behavior
on the cover.

For part~3 fix any admissible triple of marks with the specified
local data. At every nonzero level the graph is connected, regular and
bipartite by Lemma~\ref{lem:alllevels}. The forms of \(dI\mp A\)
are the sums of \(|f(x)\mp f(y)|^2\) over edges. Thus the
valencies are simple and no eigenvalue has larger absolute value.
Take a putative open outlier of either sign. On a positive level
we have the simultaneous solution of \eqref{eq:out}. For a level
with a zero entry use Section~\ref{sec:larger}, so the same solution
at the positive level also satisfies \eqref{eq:keep}.
Propositions~\ref{prop:occurrence} and~\ref{prop:forced} give
one embedded copy with \eqref{eq:separate}. The positive ordinary
rank and the first two lines of \eqref{eq:rankmean} require a
matching linear occurrence. The first test in
Section~\ref{sec:band} forces every match to have length two.

If a depth vanishes, Proposition~\ref{prop:nomatch} excludes
every such match. In particular we may use the same place
\(\ma\) at all levels of \(X_h\). This argument at length two
needs only the shifted good trace products and the marked
calculation. If all depths are positive we use the last line
of \eqref{eq:rankmean}, which excludes a positive rank made
entirely of length-two contributions. This second proof also
works by pullback for every level with a zero entry. Both signs
of an adjacency eigenvalue were retained throughout.
Lemma~\ref{lem:end} treats equality.
The cycle count is proved in Appendix~\ref{app:cycles}.
\end{proof}

\appendix

\section{Uniform upper bounds}\label{app:bounds}
For any admissible marks use the embedding of Lemma~\ref{lem:fit}.
Write \(r=\lceil h/2\rceil\).
A simple choice already gives a common witness at every depth.
Let \(j\) be the least odd integer at least \(r\).
For \(x=uS^jA_1A_2\) all four prescribed valuations are odd.
In odd characteristic the discriminant \(x(x+4)\) then has odd
valuation. In characteristic two \(1/x\) has an odd pole, giving
a nonzero Artin--Schreier class. By Lemma~\ref{lem:root} the depths
are \((2j,2,2)\) and the translation length is \(8j+50\le4h+62\).
We improve this in two steps.

\subsection{A shorter element in both groups}
\begin{corollary}\label{cor:both}
On the same data there is a witness of depths \((2r,2,2)\) giving
\[
  \girth(X_h)\le\girth(Y_h)\le 8r+48+2\cdot\one_{2\mid r}\le4h+54 .
\]
\end{corollary}
\begin{proof}
Put \(H_0=A_1A_2\) and \(x=\lambda S^rH_0 g\), where \(g\) is
specified below. For \(g(0)\ne0\) choose \(\lambda\in\F_q^\times\)
so \(2+x(0)\) is the trace of a norm-one
\(\tau\in\F_{q^2}\setminus\F_q\). Such elements exist since the
kernel has size \(q+1\) and at most two belong to \(\F_q\).
This gives irreducible reduction at \(p_2\). For \(g=u\) any
nonzero \(\lambda\) gives a simple zero there. Both auxiliary zeros
are simple. For odd \(r\) use \(g=1\), which finishes this case.

For even \(r\), let \(\alpha\) be a root of \(S\) and \(t=T(\alpha)\).
In odd characteristic take \(g=u-1\). Then
\(H_0(\alpha)=\alpha^{12}\ma(t)\mb(t)\) and \(\lambda\) are squares
in \(\F_{q^4}^\times\), where \(\ma,\mb\) denote the base polynomials.
The norm of \(\alpha-1\) to \(\F_{q^2}\) is \(-t\), a nonsquare by
the choice of \(s\). Thus the unit part of \(x(x+4)\) is nonsquare at \(S\).

In characteristic two, expand at \(S\) with \(z=u-\alpha\) over the
residue field of constants. If
\(1/x=c z^{-r}+b z^{1-r}+\cdots\), a representation as \(v^2+v\)
would require \(b=0\) for \(r\ge4\), since \(r-1>r/2\) is odd,
and \(b^2=c\) for \(r=2\). Write \(L=H_0'(\alpha)/H_0(\alpha)\).
Since \(S^r\) is a square, \(b/c=L+g'(\alpha)/g(\alpha)\).
For \(r\ge4\) one of \(g=1,u\) makes this nonzero. For \(r=2\)
use \(g=1\). Cancellation would require
\(L^2=\lambda S'(\alpha)^2 H_0(\alpha)\).
But \(uT'=T\) gives \(\alpha L\in\F_{q^2}\) and
\(S'(\alpha)=\alpha t s'(t)\). Multiplication by \(\alpha^2\)
puts the left side in \(\F_{q^2}\) and the right side in
\(\alpha^{16}\F_{q^2}^\times\), impossible since the sixteenth
power is a field automorphism and \(\alpha\) has degree four.
This proves \eqref{eq:fourfields} and the degree gives the claim.
\end{proof}

\subsection{Using full auxiliary levels on the target}

\begin{proposition}\label{prop:target}
For the same tower, with \(r=\lceil h/2\rceil\),
\[
  4h\le\girth(X_h)
    \le 8r+26+2\cdot\one_{\{q\ {\rm odd},\ 2\mid r\}}\le4h+32 .
\]
The elements constructed for this upper bound have depth zero at
both auxiliaries and therefore lie outside \(\Gamma_{h11}\).
\end{proposition}

\begin{proof}
We seek \(x=S^r f\) satisfying \eqref{eq:fourfields}, with \(f\)
chosen uniformly among polynomials over \(\F_q\) of degree at most
\(d=13\), or \(d=14\) when \(q\) is odd and \(r\) even. At \(A_1,A_2\)
it suffices that the reductions of \(P_x\) be irreducible. We first
control how often both events occur under one linear constraint.

\paragraph{Correlation at one auxiliary.}
Set \(Q=q^{12}\). Write \(I(v)\) for the indicator of irreducibility
of \(Z^2-(2+v)Z+1\) over \(\F_Q\). Pair the nonbase norm-one
elements of \(\F_{Q^2}\) with their inverses. This gives mean
\(\mu=(Q-1)/(2Q)\) in odd characteristic and \(1/2\) in characteristic
two. With \(I_c=I-\mu\), for \(a\in\F_Q^\times\) we have
\begin{equation}\label{eq:shift}
  \left|\mathbb E_v I_c(v)I_c(v+a)\right|\le q^{-6}.
\end{equation}

Indeed for odd \(q\), \(1-2I(v)\) is the quadratic character of
\(v(v+4)\) with zeros replaced by \(+1\). For disjoint root sets
the product before replacement has sum of modulus at most
\(2\sqrt Q+1\). The smooth completion of the monic squarefree
quartic double cover has genus one and two rational points at
infinity, so this follows by Hasse--Weil \cite[Cor.~1.3]{Ko}.
In odd characteristic distinct translates of this pair share at most one root. If one is shared, remove the square
factor to get a quadratic character sum of \(-1\) with one point
omitted. Here the sum on two distinct monic linear factors is
\(-1\) by the fractional linear change given by their ratio.
Replacement costs at most four in the sum.

For even \(q\) the sign is \((-1)^{\Tr(1/v)}\) at \(v\ne0\), with
absolute trace, and \(+1\) at zero. The Artin--Schreier cover given
by \(1/v+1/(v+a)\) has genus one by its two simple poles
(each different exponent is two), one rational point over each pole
and two at infinity. Counting points bounds the sum off the poles
by \(2\sqrt Q+1\) in modulus. Restore at most two terms. In both
cases divide by \(Q\), subtract the squared sign mean (at most
\(Q^{-2}\)), and divide by four. Since \(Q\ge4096\) this proves
\eqref{eq:shift}.

\paragraph{Two evaluations with one linear constraint.}
Set \(D_i=I(x\bmod A_i)\), \(U_i'=D_i-\mu\), identifying each
residue field with \(\F_Q\). Condition on a value of
\(\ell=x(0)\) or \(\ell=x'(0)\). Either auxiliary evaluation
remains uniform since its kernel contains \(A_i\) or \(uA_i\)
respectively on which \(\ell\ne0\). We claim
\begin{equation}\label{eq:pair}
 \mathbb E(D_1D_2\mid\ell)
 \ \ge\ \mu^2-\frac1{4q^{d-12}}-q^{-6}.
\end{equation}
In the direction space \(\ker\ell\), let \(V_i\) be the kernel of
evaluation modulo \(A_i\). It has size \(q^{d-12}\) and injects
under the opposite evaluation since \(d<24\).
Average \(U_1'U_2'\) after translating \(f\) by independent uniform
elements of \(V_1,V_2\). For fixed \(f\) this factors into the
two averages of \(U_i'\) over the opposite kernel.
The mean square of each average is at most
\(1/(4q^{d-12})+q^{-6}\). Indeed two identical shifts contribute
variance at most \(1/4\), and for distinct shifts apply
\eqref{eq:shift} to their difference. Cauchy--Schwarz proves
\eqref{eq:pair}.

\paragraph{Odd \(r\) or even \(q\).}
Take \(d=13\) and prescribe \(x(0)\) using \(\tau\) as in
Corollary~\ref{cor:both}. The right side of \eqref{eq:pair} exceeds
\(q^{-4}\). Even replacing \(\mu\) by \((1-q^{-12})/2\) gives a
positive margin at two, increasing with \(q\).
The residue of \(f\bmod S^2\) is uniform by the Chinese remainder
theorem since \(\deg(uS^2)=9\). For odd \(r\) exclude \(S\mid f\),
of probability \(q^{-4}\), leaving odd order at \(S\).

For even \(r\) in characteristic two allow a simple zero of \(f\)
at \(S\), which gives odd order \(r+1\), and exclude a double or
higher zero. For a unit \(f\), given \(f(\alpha)\), the derivative
\(f'(\alpha)\) is uniform in \(\F_{q^4}\) by separability of \(S\).
In the preceding expansion \(c\) is fixed and
\(b/c=f'(\alpha)/f(\alpha)\). Exclude just \(b=0\) for \(r\ge4\)
or \(b=\sqrt c\) for \(r=2\). The total exclusion probability is
\(q^{-8}+(1-q^{-4})q^{-4}=q^{-4}\). Subtraction from
\eqref{eq:pair} suffices without any independence at \(S\).

\paragraph{Odd \(q\), even \(r\).}
Take \(d=14\). Let \(s_f=f\bmod S\) and let \(\chi\) be the quadratic
character of \(\F_{q^4}\), extended by zero. We seek
\(\chi(s_f)=-1\), which makes the unit part of \(x(x+4)\)
nonsquare at \(S\). For \(q\ge5\) use \(\ell=x(0)\) and let
\(W(\ell)\) indicate irreducible reduction at \(p_2\), with mean
\(\delta=(q-1)/(2q)\). For \(q=3\) use \(\ell=x'(0)\) and
\(W=\one_{\ell\ne0}\), with \(\delta=2/3\). Indeed \(x(0)=1\)
gives irreducible reduction over \(\F_3\). At \(0,2\) the derivative
condition gives a simple zero of the discriminant. This argument
works even if the characteristic divides \(r\).

For either choice of \(\ell\), \(s_f\) is uniform conditionally,
by varying \(\ell\) on the kernel using \(S\) or \(uS\).
For \(i=1,2\) the same two-kernel calculation as in
\eqref{eq:pair} gives
\begin{equation}\label{eq:linear}
 \left|\mathbb E(\chi(s_f)U_i'\mid\ell)\right|
 \ \le\ \frac1q\sqrt{\frac1{4q^{10}}+q^{-6}}\le\frac2{q^4}.
\end{equation}
In fact the kernels modulo \(S\) and \(A_i\) in \(\ker\ell\)
have dimensions ten and two, with zero intersection since \(14<16\).
Averaging \(U_i'\) over the former gives the square root bound.
Averaging \(\chi\) over the latter gives mean square at most \(q^{-2}\),
since correlation at any nonzero shift is \(-q^{-4}\) by the
quadratic sum.

\paragraph{The term involving all three residue fields.}
For normalized additive Fourier coefficients of \(W\) on \(\F_q\)
put \(L=\sum_\psi|\widehat W(\psi)|/\delta\).
Parseval and Cauchy--Schwarz give
\[
 L\le1+\sqrt{(q-1)(1-\delta)/\delta}
 \le
 \begin{cases}2 & q=3,\\ 1+\sqrt{q+1} & q\ge5.\end{cases}
\]
We prove
\begin{equation}\label{eq:three}
 |\mathbb E\,W(\ell)\chi(s_f) U_1'U_2'|/\delta\le L/(4q).
\end{equation}
Fix an additive character \(\psi\) in the expansion of \(W\).
Use the full space of fifteen coefficients before conditioning.
The kernels modulo \(A_1,A_2\) now have size \(m=q^3\) each
and each injects modulo \(S\). Translate \(f\) by independent
uniform elements \(b_1,b_2\) of these respective kernels.
The factor \(\psi(\ell(f+b_1+b_2))\) splits into three phases.
For fixed \(f\), the two centered factors are \(U_1'(f+b_2)\)
and \(U_2'(f+b_1)\).

Since \(s_{f+b_1+b_2}=s_f+s_{b_1}+s_{b_2}\), the matrix coupling the two lists is a submatrix of
\[
 M_{a,b}=\chi(s_f+a+b),\qquad a,b\in\F_{q^4}.
\]
It has operator norm at most \(q^2\) for counting measure, since
\(MM^*=q^4 I-\mathbf J\) by the quadratic sum, where \(\mathbf J\)
has all entries one. Restriction to subsets and multiplication
by phases preserve the bound. Dividing the bilinear sum by \(m^2\)
therefore costs \(q^2/m=1/q\) times the two root mean squares of the lists.
Averaging in \(f\) and applying Cauchy--Schwarz bounds their product
in mean by \(1/4\), since both evaluations are uniform. Summing over
\(\psi\) proves \eqref{eq:three}.

Finally \(2\cdot\one_{\chi(s_f)=-1}=1-\chi(s_f)-\one_{s_f=0}\).
Expand \(D_1D_2=(\mu+U_1')(\mu+U_2')\) in the character term.
The constant part there vanishes conditionally. The linear terms
cost at most \(2q^{-4}\) together by \eqref{eq:linear}, and deleting
\(s_f=0\) costs at most \(q^{-4}\). By \eqref{eq:pair}
and \eqref{eq:three}, twice the probability of success at all four places divided
by \(\delta\) is at least
\[
 \mu^2-\frac1{4q^2}-q^{-6}-3q^{-4}-\frac L{4q}>0 .
\]
This exceeds \(0.017\) at \(q=3\) and \(0.060\) at \(q=5\)
using \(L\le7/2\) at five. The bound using \(1+\sqrt{q+1}\)
improves thereafter since its ratio to \(q\) decreases.

Thus in all cases \eqref{eq:fourfields} holds for some \(x\)
of degree at most \(4r+d\), with \(v_S(x)\ge r\) and
\(v_{A_i}(x)=0\). Place the root as above. The resulting element
has moving depth at least \(2r\) and auxiliary depths zero.
Its length is at most \(8r+2d\), and \(8r\le4h+4\).
The lower bound follows from Proposition~\ref{prop:lower}.
\end{proof}

\section{The binary progression and its lifts}\label{app:binary}
In this appendix \(P,Q\) are the two sextics of
Section~\ref{sec:sharp}. We consider the actual lift of the
constructed cycle and the complete equality test within the
fitted subgroup. Both use just the degree-twelve residues.

\paragraph{The binary lift.}
At \(q=2\) both component orders in Lemma~\ref{lem:powers}
are \(4097=17\cdot241\) for \(r\equiv3\cdot2^j\bmod4095\).
Here is a calculation using only degree-twelve residues. For
\(A=u^6P(u+u^{-1})\) or \(u^6Q(u+u^{-1})\), reduce modulo \(A\)
and form
\[
 L_0=0,\qquad L_1=S^3,\qquad L_{n+1}=S^3 L_n+L_{n-1}.
\]
Thus \(L_n=z^n+z^{-n}\) for the corresponding root \(z\), and
\(L_n=0\) exactly when \(z^n=1\), since a field of characteristic
two has no element of order two. The following entries are the
exponents of the nonzero terms in the remainder in \(u\).
\[
 \begin{array}{c@{\qquad}cc}
 &L_{17}&L_{241}\\ \hline
 P&0,1,3,6,7,9&0,2,5,6\\
 Q&0,5,6,8&3,4,6,7,8,9
 \end{array}
\]
The numbers \(17,241\) are prime by trial division up to their
square roots. Since the orders divide \(4097\), these two nonzero remainders
in each row prove the assertion. In particular the exhibited
cycle of length \(24\) in \(X_6\) first closes in \(Y_6\) after
\(4097\) turns. There are shorter cycles upstairs by
Corollary~\ref{cor:both}.

\begin{proposition}\label{prop:binaryclasses}
For \(q=2\) the fitted subgroup attains \(8r\) at depth \(2r\)
in exactly \(1344\) residue classes modulo \(4095\).
The least period of this subgroup test is \(4095\).
\end{proposition}
\begin{proof}
Only the two auxiliary traces vary. In
\(\F_2[u]/(u^6P(u+u^{-1}))\) and the corresponding field for \(Q\),
use \(S=1+u+u^2+u^3+u^4\). Repeated squaring gives
\(S^{117}=1\) in the first field and \(S^{1365}=1\) in the second.
The two periods have gcd \(39\) and lcm \(4095\).
For \(a\bmod39\), count the lifts of \(a\) in each period with
\(\Tr(S^{-r})=1\). Doubling \(a\) preserves each count by Frobenius.
Here are the representatives of its orbits, with the two counts.
\[
\begin{array}{c|rrrrr}
 a&0&1&3&7&13\\ \hline
 \text{orbit size}&1&12&12&12&2\\
 P&0&2&2&2&0\\
 Q&16&16&20&20&8
\end{array}
\]
For a direct calculation of a row of period \(M\), start each column
at \(z=S^{M-a}\). Repeat \(M/39\) times, adding
\(\sum_{i=0}^{11}z^{2^i}\) as an integer zero or one and replacing
\(z\) by \(zS^{M-39}\), reducing in the indicated field.
The Chinese remainder theorem gives one joint class per compatible
pair, hence \(12\cdot2(16+20+20)=1344\).
For \(l=3,5,7,13\), respectively, the pairs
\((6,1371),(1,820),(1,586),(3,318)\) differ by \(4095/l\).
The same trace test passes just the first, second, second and
first member, respectively. Since every proper divisor of \(4095\)
divides one of these four shifts, this proves minimality.
\end{proof}

\section{Counting shortest cycles on the fixed binary tower}\label{app:cycles}
We prove part 4 of Theorem~\ref{th:main}. In fact the proof applies
to every odd \(r\) passing the four field tests for \(x=S^r\).
Write the sextics \(P,Q\) in the order of Section~\ref{sec:sharp}.
For \(\omega^2+\omega+1=0\) take the first mates of \(s,P,Q\)
to be
\[
 T+\omega,\qquad T^3+\omega T^2+T+\omega^2,\qquad
 T^3+\omega T^2+\omega^2T+\omega .
\]
Multiplication by the conjugates recovers the three primes. Use
\(T=u+u^{-1}\), \(S=u^2s(T)=u^4+u^3+u^2+u+1\), the commuting
quartic presentation of Section~\ref{sec:data}, and the single
embedding of Lemma~\ref{lem:fit} with \(p_1=\infty,p_2=0\).
Keep the full self-dual stabilizer at \(T=0\). Write
\(\Gamma_h=\Gamma_{h00}\), including \(\Gamma_0=\Gamma_{000}\).
Thus no auxiliary residue condition is added to the graph.
The full unit test of Section~\ref{sec:aux} uses \(Q_w=64\)
and \(\zeta(\Phi_w)=8\) at \(P\). At infinity \(Q_w=4\).
The valencies are simple and equal to \(9,-9\) and the remaining band
is \([-4\sqrt2,4\sqrt2]\).

\paragraph{A bound on poles.}
Put \(K=F'=\F_2(u)\), \(J=E'=\F_4(u)\), and \(R=\F_2[u]\)
in this appendix. Let \(L=K(y)\), \(y^2+S^r y+1=0\).
For \(a=(r+1)/2\), set
\[
 z=(y+1)/S^r,\qquad z^2+z=S^{-r},\qquad
 W=S^az,\qquad W^2+S^a W=S.
\]
The integral closure \(\OO_L\) of \(R\) is \(R+RW\).
Indeed the trace of \(A+BW\) is \(BS^a\), determining integrality
of the coefficients away from \(S\) for any integral element.
At \(S\) the equation is Eisenstein and the two terms have opposite
valuation parity when nonzero. The two places \(P_+,P_-\) above
\(p_1\) are rational and
\(\operatorname{div} y=4r(P_+-P_-)\) after labeling, by the two
slopes at infinity and integrality of \(y,y^{-1}\) elsewhere.
An integral element with poles at most \(2r+1\) there belongs to
\(R\). Otherwise its trace has degree at least \(4a=2r+2\).
A smaller positive generator of the unit valuations would divide
\(4r\), hence be at most \(2r\), contradicting this pole bound
since a base function has equal valuations there. The constants
are binary, so \(\OO_L^\times=\langle y\rangle\).

\paragraph{Split places of degree \(d_0=2r+1\).}
At \(S\) the different is generated by \(S^a\) by the integral
basis, with exponent \(r+1\). All other places are unramified.
Riemann--Hurwitz gives genus \(2r+1\), since \(\deg S=4\).
For \(d_0\ge11\), Hasse--Weil \cite[Corollary 1.3]{Ko} gives at least
\[
 2^{d_0}+1-2d_0\,2^{d_0/2}-2^{d_0/3+3}\ \ge\ 2^{d_0}/4
\]
points of exact degree \(d_0\) over the binary constants,
counting conjugates. Indeed every proper subdegree divides the
odd integer \(d_0\), so the degree-two map to the line costs at most
\(\sum_{e\le d_0/3}2(2^e+1)\le 2^{d_0/3+3}\) points.
The two subtracted terms divided by \(2^{d_0}\) decrease from \(d_0=11\),
where their sum is below \(3/4\). Inert places have even degree,
and ramified places and the two infinities are excluded by degree.
There are therefore at least \(2^{d_0}/(4d_0)\) places above split
primes of degree \(d_0\).

The case \(r=1\) fails one auxiliary test. For \(r=3\) the following
pairs \((m,z)\) give ten distinct split degree-seven primes.
Each hexadecimal digit string encodes the binary coefficients
in ascending order from its least significant bit.
\[
\begin{array}{c|rrrrrrrrrr}
m&83&8f&a7&ab&b9&cb&d5&f1&f7&fd\\
z&26&0a&60&4c&38&4c&34&74&48&76
\end{array}
\]
For each column, reduction gives \(S^3(z^2+z)=1\bmod m\)
and \(u^{128}=u\bmod m\), with \(m(0)=m(1)=1\).
Since seven is prime these checks give irreducibility and two
branches. Thus there are at least twenty such places.

Two distinct chosen places \(P',Q'\) have distinct complete
divisor classes. A function of divisor \(P'-Q'\), multiplied
by the monic prime below \(Q'\), would be integral with pole
orders at most \(2r+1\) at the two infinities. It would therefore
lie in \(K\). But its finite divisor is \(P'+\iota Q'\), where
\(\iota\) is the nontrivial automorphism of \(L/K\).
Over the prime below \(P'\) its two orders are \(1,0\) for
different base primes and \(2,0\) for the same base prime.
A base function has equal orders on the two branches.
After deleting the two infinities, equality of classes allows
the extra divisor \(k(P_+-P_-)\). Reducing \(k\) modulo \(4r\)
by \(y\) shows that each finite class contains at most \(4r\)
chosen places. There are at least \(20/12>1\) classes at \(r=3\),
and at least \(2^{2r}/(8r(2r+1))>2\) for \(r\ge5\).

\paragraph{Embedding the classes.}
Use the fixed maximal orders \(\mathcal B_w\) of \(B\) off \(p_1\).
The norm adjustment and strong approximation in the proof of
Lemma~\ref{lem:root} realize any family of cosets
\(\mathcal B_w^\times b_w\), standard almost everywhere, by one
element of \(B^\times(K)\). Apply this first to put \(y\)
in the orders. Their intersections with the embedded quadratic
algebra are then the full local integral closures. Away from \(S\)
this follows from \(y=1+S^{a-1}W\), and at \(S\) from the division
valuation. For a chosen place \(P'\) take the idèle \(t_{P'}\)
of \(L\) with one uniformizer there and one elsewhere. Realize
\[
   b_{P'}=k_{P',w} t_{P',w},\qquad k_{P',w}\in\mathcal B_w^\times,
   \qquad y_{P'}=b_{P'}yb_{P'}^{-1}.
\]
The last element is locally an order-unit conjugate of \(y\).
It belongs to \(\Gamma_{2r}\) and translates by \(8r\)
by Lemma~\ref{lem:root}. Its axis projects to a simple shortest
cycle, since a premature repetition would contradict the girth.

\newpage
\paragraph{Conjugacy in the ambient group.}
Suppose that \(g\in\Gamma_0\) conjugates \(y_{P'}\) to
\(y_{Q'}^{\pm1}\). It fixes \(x=y_{P'}+y_{P'}^{-1}=S^r\),
which generates \(J/E\) by its unequal valuations at the two
infinities. Thus \(g\in B_J^\times\). Put
\(\delta=\Nrd_{B_J/J}(g)\). On every finite branch the eigenvalues
of \(g,g^{-1}\) are integral by the ambient lattices or division
orders. Their products on each binary block give \(\delta^{\pm1}\).
The two infinite places are fixed by bar and
\(\delta\bar\delta=1\), so \(\delta\) is constant. The ambient
determinant is \(\Nm_{J/E}(\delta)=\delta^2=1\). Hence
\(\delta=1\), and quaternion conjugation and \(*\) both give
\(g^{-1}\), forcing \(g\in B^1(K)\).

At division places norm one gives order units. At every other
\(w\ne p_1\) the fit includes elementary unipotents supported
on that branch. Subtracting the identity and multiplying gives
all four matrix units as lattice endomorphisms there. The nonzero
block of \(gE_{ij}\) has eigenvalues \(0,g_{ji}\), proving entrywise
integrality. Apply this also to \(g^{-1}\). This argument includes
the branch over wild zero. At either auxiliary division place,
unit conjugation fixes the commutative residue field. The common
residue of the \(y_{P'}\) differs from its inverse because \(x\)
has nonzero residue. Thus only the positive sign is possible.

Now \(f=b_{Q'}^{-1}gb_{P'}\in L^\times\) by centralization of \(y\).
Since \(t_{Q',w} f t_{P',w}^{-1}\) is an order unit, the intersection
property gives \(\operatorname{div}_{\rm fin} f=P'-Q'\).
Conversely that divisor makes \(b_{Q'} f b_{P'}^{-1}\) an order unit
off \(p_1\), with norm a nonzero binary constant, hence one.
This gives the desired conjugacy. Taking \(P'=Q'\) gives
\(C_{\Gamma_0}(y_{P'})=\langle y_{P'}\rangle\subseteq\Gamma_{2r}\).

\paragraph{Counting the orbits.}
Even \(\Gamma_0\) acts freely on vertices here. For a torsion
element \(g\in H(F)\), \(\F_4[g]\) is a finite field of size
\(4^m\) with \(m\mid16\) by its compositum with \(E\) in \(D\).
The adjoint acts on this field by \(2^m\)-power, of order two
and nontrivial on \(\F_4\). Thus \(m\) is odd and equals one.
The scalar satisfies \(g^4=1\), hence is one. Vertex stabilizers
are finite by discreteness.

Let \(g\in\Gamma_0\) carry one projected polygon to another.
Choose a vertex \(v\) on the first axis and a vertex over the
image of its projection on the second axis. Thus for some
\(a\in\Gamma_{2r}\), the latter vertex is \(agv\).
A single circuit from it lifts uniquely. Its endpoint is both
\(ag y_{P'}v\) and \(y_{Q'}^{\pm1}agv\). Both translations
after alignment lie in \(\Gamma_{2r}\) by normality, so vertex
freeness gives \(ag y_{P'}(ag)^{-1}=y_{Q'}^{\pm1}\).
Conversely such conjugacy carries the axes to one another.
Inversion is impossible, and for \(P'=Q'\) the centralizer calculation
gives \(ag\in\langle y_{P'}\rangle\subseteq\Gamma_{2r}\).
Hence \(\Gamma_0/\Gamma_{2r}\) acts freely on these polygons
and distinct finite classes give distinct orbits. The group order is
\(85N/N_1\) by \eqref{eq:index}, since \(I_1(4)=85\).
There is no further division by the length or by two.
Finally \eqref{eq:size} gives \(N/N_1=2^{15r-7}\) for odd \(r\).
The progression \(3+8190j\) passes by Theorem~\ref{th:progressions},
and the asserted estimate follows.

\paragraph{Acknowledgment.}
The proofs in this paper were developed and checked with assistance from AI tools provided by OpenAI.
\clearpage
\phantomsection
\pdfbookmark[1]{References}{references}

\end{document}